\documentclass[11pt,reqno]{amsart}

\usepackage{amsmath,amssymb,amsfonts,amsthm,latexsym,enumerate,tikz}
\usepackage{amssymb,booktabs,array,xcolor}
\usepackage[margin=28mm]{geometry}
\usepackage[
  colorlinks=true,
  linkcolor=red,
  citecolor=red,
  urlcolor=red,
  pagebackref=true
]{hyperref}

\newcommand{\Z}{\mathbb Z}
\newcommand{\C}{\mathbb C}
\newcommand{\Q}{\mathbb Q}
\newcommand{\F}{\mathbb F}

\newcommand{\ind}{\mathbf 1}
\newcommand{\per}{\operatorname{Per}}
\newcommand{\ord}{\operatorname{ord}}

\newcommand{\ii}{\mathrm i}
\newcommand{\Ha}{Haj\'os}
\newcommand{\ReD}{R\'edei}

\DeclareMathOperator{\supp}{supp}

\begin{document}

\newtheorem{theorem}{Theorem}[section]
\newtheorem{lemma}[theorem]{Lemma}
\newtheorem{corollary}[theorem]{Corollary}
\newtheorem{proposition}[theorem]{Proposition}
\newtheorem{conjecture}[theorem]{Conjecture}
\theoremstyle{definition}
\newtheorem{definition}[theorem]{Definition}
\newtheorem{problem}[theorem]{Problem}
\newtheorem{claim}[theorem]{Claim}
\newtheorem{question}[theorem]{Question}
\newtheorem{remark}[theorem]{Remark}
\newtheorem{answer}[theorem]{Answer}

\def\Answer{\par\noindent{\em Answer to Question}}
\def\ce{\par\noindent{\em Counterexamples of Conjecture}}

\date{}

\title[Haj\'os maximal subgroups and the R\'edei property]{The R\'edei property for finite abelian groups with Haj\'os maximal subgroups}

\author{Xiaomeng Wang$^*$}
\address{School of Mathematics and Statistics, Lanzhou University, Lanzhou, Gansu 730000, P.\,R. China}
\email{wangxiaomeng@lzu.edu.cn}


\thanks{*Corresponding author}

\begin{abstract}
Let $G$ be a finite abelian group. We prove that $G$ has the R\'edei property whenever every maximal subgroup has the Haj\'os $2$-property, answering a question of  Szab\'o and Sands. In other words, if every factorization of every maximal subgroup of $G$ has a periodic factor, then in every factorization $G=A\oplus B$ one of $A$ and $B$ lies in a coset of a proper subgroup.

\medskip

\medskip

\end{abstract}

\maketitle

\section{Introduction}
Factorizations of finite abelian groups into subsets provide a
natural setting in which to study the interplay between algebraic structure and additive combinatorics. A central question is whether the structure of a group imposes restrictions on the periods of the factors in every factorization. Two classical properties, the Haj\'os property and the R\'edei property, express different types of such restrictions. The purpose of this paper is to investigate how these properties are related through the maximal subgroups of a finite abelian group.

Throughout the paper, all groups are finite and abelian, and we use additive notation. The identity element is denoted by $0$. For a positive integer $m$, let $C_m=\mathbb Z/m\mathbb Z$ denote the cyclic
group of order $m$. For subsets $A,B$ of $G$, put $A+B=\{a+b:a\in A,\ b\in B\}$. The sum is \emph{direct}, written $A\oplus B$, if the addition map on $A\times B$ is injective. Equivalently, \[
 (A-A)\cap(B-B)=\{0\}
\]
when both sets are nonempty. A \emph{factorization} $G=A\oplus B$ therefore gives each element of $G$ a unique representation and satisfies $|A||B|=|G|$. If $G=A\oplus B$, $B$ is a \emph{complement} of
$A$ in $G$. A factorization $G=A\oplus B$ is \emph{normalized} if $0\in A\cap B$. For a subset $X\subseteq G$, let
\[
 \langle X-X\rangle
   =\langle a-a':a,a'\in X\rangle
\]
be the subgroup generated by all differences of elements of $X$. A set $X$ \emph{affinely generates} $G$ if
$\langle X-X\rangle=G$. This condition fails exactly when $X$ lies in a coset of a proper subgroup. A factorization has \emph{full rank} if both factors affinely generate $G$.

An element $x$ of a group $G$ is a \emph{period} of $X\subset G$ if $X+x=X$. A subgroup $K\leq G$ is called a \emph{period} of a subset $X$ if $X+K=X$. The set of all periods of $X$ is a subgroup, denoted by \[\operatorname{Per}(X)=\{x\in G:X+x=X\}.\]
A set is \emph{periodic} if it has a nonzero period, and
\emph{aperiodic} otherwise. If $K\leq \operatorname{Per}(X)$, then $X$ is a union of $K$-cosets.

A nontrivial group $G$ has the \emph{Haj\'os $2$-property} if every factorization of $G$ has a factor invariant under some nonzero translation.  A group with the H\'ajos 2-property will be called a H\'ajos group. Thus, throughout this paper, the term ``H\'ajos group'' refers precisely to a group with the H\'ajos 2-property.  A nontrivial group $G$ has the \emph{R\'edei property} if it in every factorization one factor lies in a coset of a proper subgroup. By  convention the trivial group has the R\'edei property \cite{SS}. These two properties concern different features of a factorization: the Haj\'os $2$-property guarantees a translation symmetry in at least one factor, whereas the R\'edei property rules out a factorization in which both factors affinely generate the whole group.

It is known that every Haj\'os group has the R\'edei property
\cite[Lemma~1]{Groups}. This raises a natural question about
the extent to which the R\'edei property can be detected from
the subgroup structure of a group. In particular, Szab\'o and
Ward studied conditions on maximal subgroups that imply the
R\'edei property and established the implication for several
families of finite abelian groups \cite{SW}. They also considered
the role of the Haj\'os $2$-property in this problem.
Subsequently, Szab\'o and Sands asked whether the R\'edei
property follows whenever every maximal subgroup has the
Haj\'os $2$-property; see \cite[Problem~5.1]{SS}. The aim of this paper is to answer this question affirmatively.

\begin{theorem}\label{thm:scope:intro}
Let $G$ be a finite abelian group. If every maximal subgroup of $G$ has the Haj\'os $2$-property, then $G$ has the R\'edei property.
\end{theorem}
Theorem~\ref{thm:scope:intro} establishes a general implication
from a condition on all maximal subgroups to a factorization
property of the whole group. Its proof does not follow from
the classification of Haj\'os groups alone. Instead, we first
use that classification to restrict the possible group
structures and then analyze full rank factorizations of the
remaining groups.

There is also a connection with R\'edei's factorization
conjecture in three-dimensional elementary abelian groups.
For $G=C_p^3$, where $p$ is prime, the conclusion of
Theorem~\ref{thm:scope:intro} states that every normalized
factorization has a factor contained in a plane through the
origin. This is precisely the three-dimensional
R\'edei factorization statement \cite[Problem~5]{Redei}.
Szab\'o and Ward proved this statement for $p\leq 11$
\cite{SW98}, and Szab\'o treated the case $p=13$ \cite{S13}.
More recently, Deng, Li and Zhang proved it for every prime
$p$ \cite[Theorem~1.2]{DLZ2026}. We mention this connection
to place our main theorem in the broader study of
factorizations of finite abelian groups. For related results
on the R\'edei property, see \cite{BGS,KMNS26,Somlai,Construct}.

The proof of Theorem~\ref{thm:scope:intro} combines structural
reductions with a detailed analysis of factorizations in
mixed groups. Sands's classification of Haj\'os groups
\cite{Sands}, as recorded in \cite{Groups}, provides the
starting point for restricting the possible maximal-subgroup
types. The remaining cases are treated according to the
structure of their primary components. In particular, we
use quotient arguments to control periods and affine
generation, and projection onto cyclic components to study
the interaction between the two factors.

A key difficulty occurs for groups of the form
$H\times C_{q^k}$, where $q$ is a prime not dividing $|H|$.
When one factor has size coprime to $q$, its projection onto
$H$ is injective, and the cyclic slices of the other factor
give complementary subsets of $H$. When both factor sizes
are divisible by $q$, this direct projection argument is
no longer available. We then retain the coordinate modulo
$q^{k-1}$ and compare the possible choices of the highest
cyclic coordinate. This comparison, together with the
lifting of periods from suitable quotients, allows us to
exclude full-rank factorizations in the remaining cases.

\noindent\textbf{Organization of the paper.}
The rest of this paper is organized as follows. In Section~\ref{sec:basics}, we derive the list of groups in Table~\ref{tab:1} and establish the projection and character identities. In Section~\ref{sec:slice}, we show when the highest digit can be chosen independently in each residue class modulo $q^{k-1}$. In Section~\ref{sec:odd}, we treat groups with a noncyclic $p$-primary component for some odd prime $p$, including the two groups of order $36$ in Table~\ref{tab:1}. For groups with a noncyclic $2$-primary component, we study two-element complements after projection along a coordinate of prime order in Section~\ref{sec:prime}. In Section~\ref{sec:powers}, we show when periods lift from the quotient modulo $q^{k-1}$. Combining these results, we prove Theorem~\ref{thm:scope:intro} in Section~\ref{sec:final}.

\section{Preliminaries}\label{sec:basics}

This section collects the elementary tools used later including primary components, periods, characters, Fourier inversion, cyclotomic coefficients and slices.

\subsection{Primary components and maximal subgroups} The letters $p,q,r,s$ denote primes. We write $\ord(x)$ for the order of $x$ and $\exp G$ for the exponent of a group $G$, and $v_p(m)$ for the exponent of $p$ in a positive integer $m$. Thus $\Omega(m)=\sum_p v_p(m)$ counts prime factors with multiplicity. The \emph{$p$-primary component} $G_p$ consists of the elements of $p$-power order, including zero. We call $G$ \emph{mixed} if at least two distinct primes divide $|G|$.

The Chinese remainder theorem \cite{DF} lets us prescribe a multiplier modulo each of several pairwise coprime integers. In particular, a subgroup of a product of groups of pairwise coprime orders is the product of its projections.
Indeed, a multiplier equal to $1$ on one component and $0$ on the others isolates that component. Thus we can check  affine generation component by component. A \emph{pure period} is a period supported on one component. For components of pairwise coprime orders, a period projects to a pure period on each component. For a finite abelian $p$-group, write its cyclic decomposition as $C_{p^{e_1}}\times\cdots\times C_{p^{e_t}}$, with $e_1\ge\cdots\ge e_t\ge1$. We call $(e_1,\ldots,e_t)$ its
\emph{ partition} and append zeros when comparing two such
partitions.

 The subgroup embedding criterion is termwise comparison
of these partitions. Every quotient of a finite abelian group is
therefore isomorphic to a subgroup. We use these consequences of
the structure theorem in \cite[Section~5.2]{DF}.

\begin{lemma}\cite{DF}\label{lem:max-types}
The maximal subgroup types of a finite abelian $p$-group are obtained by lowering one cyclic exponent by one and deleting a zero exponent. For a general finite abelian group, this operation takes place in one primary component.
\end{lemma}

The classification completed by Sands \cite{Sands}, in the form recorded in \cite{Groups}, says that the \Ha\ groups are
precisely the nontrivial subgroups of the groups in
\begin{equation}\label{eq:list}
\begin{gathered}
 C_{p^k q},\quad C_{p^2q^2},\quad C_{p^2qr},\quad C_{pqrs},\\
 C_{p^3}\times C_2^2,\quad C_{p^2}\times C_2^3,\quad
 C_p\times C_4\times C_2,\quad C_p\times C_2^4,\\
 C_p\times C_q\times C_2^2,\quad C_p\times C_3^2,\quad
 C_9\times C_3,\quad C_{2^k}\times C_2,\quad C_4^2,\quad C_p^2 .
\end{gathered}
\end{equation}
Here $k\ge1$ and the variable primes in a single entry are distinct. A variable prime may equal a fixed prime $2$ or $3$ in that entry.
We call \eqref{eq:list} \emph{Sands's list}. The exponent of each group in the last two rows divides an order in the first row, so the first row alone suffices for cyclic groups. Lemma~\ref{lem:max-types} shows that the \Ha\ $2$-property passes to
nontrivial subgroups and quotients.

\subsection{Quotients and periods}
For any subgroup $K\le G$, $X/K$ denotes the image of a subset $X$ in the quotient $G/K$. If $G=A\oplus B$ and $K\le\per(A)$, the quotient map $\pi:G\to G/K$ gives
\[  G/K=\pi(A)\oplus\pi(B)\qquad\text{ and }\qquad |\pi(B)|=|B|. \]
The two images cover the quotient by addition, and their sizes multiply to $|G/K|$. Both images still affinely generate if both factors did. This is the quotient argument of \cite[Lemma~1]{Groups}.

Every proper subgroup of $G$ lies in a maximal subgroup. Hence the
hypothesis of Theorem~\ref{thm:scope:intro} implies
\begin{equation}\label{eq:hyp}
 \text{every nontrivial proper subgroup of $G$ is a \Ha\ group.}
\end{equation}
We use the following special case of \cite[Lemma~3]{HOS}.

\begin{lemma}\label{thm:aperiodic}
Let $G$ be an abelian group. If every nontrivial proper subgroup of $G$ is Haj\'os, then both factors in every full rank factorization of $G$ are aperiodic.
\end{lemma}
\begin{proof}
Suppose, after interchanging the factors if necessary, that $A$ has a nonzero period subgroup $K$. If $K=G$, then $A=G$ and $|B|=1$. A singleton cannot affinely generate the nontrivial group $G$, so this case is incompatible with full rank.

We now assume $0<K<G$. Note that $G/K=\pi(A)\oplus\pi(B)$. Since $A$ and $B$ affinely generate $G$, $\pi(A)$ and $\pi(B)$ affinely generate $G/K$. Since $G/K$ is isomorphic to a subgroup $H$ of $G$,  $|H|<|G|$ and so $H$ is contained in a maximal subgroup $M$ of $G$. By hypothesis $M$
is Haj\'os, $H$ is Haj\'os. Thus $G/K$ is Haj\'os and has the R\'edei property. This contradicts the full rank of $\pi(A)$ and $\pi(B)$.
\end{proof}

\subsection{Groups with more than one prime divisor}\label{sec:types}

Call a group \emph{mixed} if at least two primes divide its order. We first give a bound on $\Omega$ of noncyclic abelian group that is not Haj\'os, but every maximal subgroup is Haj\'os.
\begin{proposition}\label{lem:bound}
If $G$ is noncyclic and is not Haj\'os, but every maximal subgroup is Haj\'os, then $\Omega(|G|)\le6$.
\end{proposition}
\begin{proof}
Suppose $\Omega(|G|)\ge7$. We can choose a maximal subgroup $M$ that remains noncyclic. Indeed, if $G$ has several primary components, lower an exponent in a component different from a fixed noncyclic one. If $G$ is primary, lower a largest exponent without deleting all but one cyclic factor. The only primary case in which every such lowering is cyclic is $C_p^2$, whose order has $\Omega=2<6$. Thus $M$ is noncyclic and $\Omega(|M|)=\Omega(|G|)-1\ge6$.

By hypothesis $M$ is Haj\'os. In the list \eqref{eq:list}, all
noncyclic types except $C_{2^a}\times C_2$ have order with at most five prime factors counted with multiplicity. A noncyclic subgroup of $C_{2^a}\times C_2$ again has this form. Hence $M\cong C_{2^a}\times C_2$ with $a\ge5$. If $[G:M]=\ell$ is odd, the primary decomposition forces $G\cong C_{2^a}\times C_2\times C_\ell$. Lowering the exponent $a$ then gives a maximal subgroup $C_{2^{a-1}}\times C_2\times C_\ell$, which is not a subgroup of any group in \eqref{eq:list}. This is a
contradiction. Thus $G$ is a $2$-group. By Lemma~\ref{lem:max-types}, its exponent partition must be one of $(a+1,1), (a,2), (a,1,1)$. The first gives a Haj\'os group, contrary to our assumption on $G$.
In the second and third cases, lowering the largest exponent gives $(a-1,2)$ or $(a-1,1,1)$. Since $a-1\ge4$, neither type occurs in \eqref{eq:list} or embeds in a listed group. These are non-Haj\'os
maximal subgroups, again a contradiction. Hence $\Omega(|G|)\le6$.
\end{proof}

For a noncyclic mixed group write $G=P\times T$, where $P$ is a noncyclic primary component and $T$ is the product of the other components. In Table~\ref{tab:1} the variable primes in each row are distinct and do not divide $|P|$. In particular, $q$ or $r$ may be $2$ when $P=C_3^2$ and $T=C_{qr}$.


\begin{proposition}\label{prop:types}
A noncyclic mixed group satisfies \eqref{eq:hyp} and fails to be a \Ha\ group if and only if it occurs in the following table.
\end{proposition}

\begin{table}[htbp]
  \centering
  \renewcommand{\arraystretch}{1.18}
  \begin{tabular}{@{}ll@{}}
    \toprule
    Primary component $P$ & Complementary group $T$\\
    \midrule
    $C_p^2$ with $p\ge5$ & $C_q$\\
    $C_3^3,\ C_9\times C_3$ & $C_q$\\
    $C_3^2$ & $C_{q^2} $ with $p\ge5$,\ $C_{q r},\ C_4,\ C_2^2$\\
    \midrule
    $C_2^2$ & $C_{q^4},\ C_{q^2r},\ C_{qrs}$\\
    $C_2^3$ & $C_{q^3},\ C_{qr}$\\
    $C_2^4$ & $C_{q^2}$\\
    $C_4\times C_2$ & $C_{q^2},\ C_{qr}$\\
    $C_2^5,\ C_4^2,\ C_4\times C_2^2,\ C_8\times C_2$ & $C_q$\\
    \bottomrule
  \end{tabular}
  \caption{Noncyclic mixed groups in Proposition~\ref{prop:types}.}
  \label{tab:1}
\end{table}

\begin{proof}
Assume first that $G$ satisfies \eqref{eq:hyp} and is not a
\Ha\ group. Each primary component is proper and hence embeds in a group in \eqref{eq:list}. Moreover, any subgroup of $G$ that embeds in no group in \eqref{eq:list} must equal $G$. We consider the following two cases.

\smallskip
\textit{Case~1.} A noncyclic odd primary component.
Let $P=G_p$ be a noncyclic primary component for some odd
prime $p$, and write $G=P\times T$, where $p\nmid |T|$.
Since $P$ is a nontrivial proper subgroup of $G$, it is a
\Ha\ group by \eqref{eq:hyp}. We consider three possibilities.

\smallskip
\noindent
\textit{Subcase~1.1} The case $p\ge5$. In this case, since $P$ is a noncyclic finite abelian $p$-group, it contains
a subgroup isomorphic to $C_p^2$. By Sands's list~\eqref{eq:list}, the only noncyclic $p$-primary \Ha\ group for $p\ge5$ is $C_p^2$. Consequently, $P\cong C_p^2$.
We next show that $T$ has prime order. Choose any prime
$q\mid |T|$. Then $C_q\le T$, and hence $C_p^2\times C_q\le G$. This subgroup is not a \Ha\ group by Sands's list \eqref{eq:list}. Thus $G=C_p^2\times C_q$. In particular, $T=C_q$. This gives the first row of
Table~\ref{tab:1}.

\smallskip
\noindent
\textit{Subcase~1.2}  $p=3$ and $|P|\ge27$. In this case, since $P$ is a noncyclic $3$-primary \Ha\ group,
Sands's list implies that $P\cong C_3^3$ or $P\cong C_9\times C_3$. Choose a prime $q\ne3$ dividing $|T|$. Then $C_q\le T$. Neither $C_3^3\times C_q$ nor $(C_9\times C_3)\times C_q$ is a \Ha\ group, as neither group occurs as a subgroup of any group in \eqref{eq:list}. Thus, by
\eqref{eq:hyp}, the subgroup $P\times C_q=G$.
It follows that $G\cong C_3^3\times C_q$ or $G\cong (C_9\times C_3)\times C_q$. These are precisely the groups in the second row of Table~\ref{tab:1}.

\smallskip
\noindent
\textit{Subcase~1.3.}  $P=C_3^2$. In this case, if
$T=C_q$ for a prime $q\ne3$, then $G\cong C_q\times C_3^2$ is a \Ha\ group by the entry $C_p\times C_3^2$
in \eqref{eq:list}, contrary to our assumption that
$G$ is not a \Ha\ group. Hence $|T|$ is composite.
Choose a subgroup $T_0\le T$ whose order is a product of two primes, with repetition allowed. The group $C_3^2\times T_0$ does not occur as a subgroup of any group in \eqref{eq:list}. Thus it is not a \Ha\ group. Since it is a subgroup of $G$, condition \eqref{eq:hyp} forces $G=C_3^2\times T_0$, and so $T=T_0$. Then $ T\cong C_{q^2}$,  $T\cong C_{qr}$, or $T\cong C_q^2$, where $q,r$ are distinct from $3$. Since $C_q^2$ contains a subgroup $C_q^2$,  $G$ contains $C_3\times C_q^2$. This is a proper non-\Ha\ subgroup, contrary to \eqref{eq:hyp}. Thus the only possible noncyclic complementary component is $C_2^2$.  We have obtained the third row of the table. This completes Case 1.

\smallskip
\textit{Case 2.} All odd primary components cyclic. In this case, since the orders of distinct primary components are relatively prime, the product of all odd-order primary components is cyclic. Thus we can write $G=P\times C_n$, where $P=G_2$ is the noncyclic Sylow $2$-subgroup of $G$ and $m>1$ is odd. By Sands's list, the $2$-groups $P$  possible primary components of mixed \Ha\ groups in Sands's list  are
$P\cong C_2^2,C_2^3, C_2^4,C_4\times C_2.$ For these four possibilities, the mixed \Ha\ groups in
\eqref{eq:list} give the following possible odd parts:
\begin{equation}\label{eq:odd-orders}
\begin{array}{c|l}
 P & m>1\text{ for which }P\times C_m\text{ is a \Ha\ group}\\ \hline
 C_2^2 & q,\ q^2,\ q^3,\ qr\\
 C_2^3 & q,\ q^2\\
 C_2^4 & q\\
 C_4\times C_2 & q
\end{array}
\end{equation}
For fixed $P$ in \eqref{eq:odd-orders}, the order $m$ must be absent from its row, but each proper divisor greater than one must occur there. For $P=C_2^2$, the first excluded prime power is $q^4$. An excluded order with two distinct prime divisors contains $q^2r$ after relabeling, and one with at least three contains $qrs$. In either case the excluded divisor must equal $m$. For $P=C_2^3$ the minimal excluded orders are $q^3$ and $qr$. For both remaining rows they are $q^2$ and $qr$. The group $C_2^4\times C_{qr}$ is impossible since its proper
subgroup $C_2^3\times C_{qr}$ fails the \Ha\ $2$-property.
We now consider other noncyclic $2$-group $P$.
Let $P\cong C_{2^{\lambda_1}}\times\cdots\times
C_{2^{\lambda_s}}$ be the decomposition of the noncyclic $2$-group $P$, where $\lambda_1\ge\lambda_2\ge\cdots\ge\lambda_s\ge1$.
Since the corresponding partition has at least five parts, two parts of size at least two, three parts with largest part at least two, or two parts with largest part at least three. Thus the existence of a subgroup of $P$
 isomorphic to one of $\{C_2^5, C_4^2, C_4\times C_2^2, C_8\times C_2\}$. Now choose a prime $q\mid |T|$. Since $T$ has odd order, $q$ is odd, and $C_q\le T$. Let $Q$ be one of the four groups in $\{C_2^5, C_4^2, C_4\times C_2^2, C_8\times C_2\}$. By Sands's list~\eqref{eq:list},
none of the groups $Q\times C_q$ is a \Ha\ group. On the other hand, $Q\times C_q$ is a nontrivial subgroup of $G=P\times T$. It follows from \eqref{eq:hyp} that $Q\times C_q=G$. Consequently, $P=Q$ and $T=C_q$.

We now prove that every group in Table (\ref{tab:1}) satisfies
\eqref{eq:hyp} but is not a \Ha\ group. First, none of the groups in the table occurs as a subgroup of any group in \eqref{eq:list}. Thus every group in the table is not a \Ha\ group. It remains to prove that all its proper subgroups are \Ha\ groups. Since the \Ha\ $2$-property is inherited by subgroups,
it is enough to check the maximal subgroups.

By Lemma~\ref{lem:max-types} it remains to check the effect of decreasing one part in $P$ or $T$. Decreasing a part of $T$ leaves either $P$ alone or an allowed product. For odd $P$ the only mixed product obtained this way is $C_3^2\times C_q$. For $P=G_2$ the allowed orders are exactly those in \eqref{eq:odd-orders}.

If $P$ is odd, decreasing a part of $P$ leaves a cyclic group of order $pq$, $9q$, $3q^2$ or $3qr$, or a group of type $C_3^2\times C_q$ or $C_3\times C_2^2$. All occur in
\eqref{eq:list} or embed in a listed group. If $P=C_2^2$, the result is $C_{2m}$, covered by the first row of \eqref{eq:list}. Decreasing a part of $C_2^3$ or $C_2^4$
gives a product allowed by \eqref{eq:odd-orders}.
For $C_4\times C_2$ the new component is $C_2^2$ or $C_4$, giving an allowed product or a cyclic group of order $4q^2$ or $4qr$. Finally, decreasing a part of any $P$ in the last row of Table~\ref{tab:1} gives $C_2^4$, $C_2^3$, $C_4\times C_2$ or $C_8$. Each becomes a \Ha\ group on adjoining $C_q$. Thus every maximal subgroup passes the test, proving \eqref{eq:hyp}.
\end{proof}

\subsection{Multipliers and factor sizes}
For an integer $\mu$ put $\mu A=\{\mu x:x\in A\}$. By ~\cite[Theorem~3.17]{SS}, one can obtain that
\begin{equation}\label{eq:dilation}
 G=A\oplus B,\quad \gcd(\mu,|A|)=1
 \quad\Longrightarrow\quad
 G=\mu A\oplus B,\qquad |\mu A|=|A|.
\end{equation}
In particular, suppose $G=H\times T$, $\gcd(|H|,|T|)=1$ and
$\gcd(|A|,|T|)=1$. Let $\pi_H$ denote projection onto $H$.
Taking $\mu\equiv1\pmod{|H||A|}$ and $\mu\equiv0\pmod{|T|}$
in \eqref{eq:dilation} gives \cite[Theorem~3.18]{SS}
\begin{equation}\label{eq:project}
 G=(\pi_H(A)\times\{0\})\oplus B,\qquad |\pi_H(A)|=|A|.
\end{equation}
In particular, projection is injective on $A$.

We use two results of Szab\'o and Sands on factor sizes.
Lemma~\ref{lem:graphs} is the finite two-factor case of their
theorem for torsion abelian groups.

\begin{lemma}[\cite{SS}, Theorem~8.10]\label{lem:graphs}
If $G_q$ is cyclic and one factor in $G=A\oplus B$ has size
$q^k$ with $k\ge1$, then at least one factor is periodic.
\end{lemma}

\begin{lemma}[\cite{SS}, Theorem~5.5]\label{lem:two-cyclic}
Suppose $G_q$ and $G_r$ are cyclic, with $q\ne r$.
A factorization with a factor of size $q^{k_1}r^{k_2}$,
where $k_1,k_2\ge1$, cannot have full rank.
\end{lemma}

\begin{corollary}\label{cor:sizes}
Assume \eqref{eq:hyp} and let $G=A\oplus B$ have full rank.
If $|A|>1$ has at most two distinct prime divisors, then
$G_p$ is noncyclic for at least one prime $p$ dividing $|A|$.
\end{corollary}
\begin{proof}
If $|A|=q^k$ and $G_q$ is cyclic, then by Lemma~\ref{lem:graphs}, one of factors is  periodic, this  contradicts Lemma~\ref{thm:aperiodic}.
If $|A|$ has two distinct prime divisors $q,r$, then by
Lemma~\ref{lem:two-cyclic},  either $G_q$ or $G_r$ is noncyclic.
\end{proof}
Combining Proposition~\ref{prop:types} and  Corollary~\ref{cor:sizes}, one can obtain the following result.
\begin{proposition}\label{prop:graphs4}
For distinct odd primes $q,r,s$, the following size pairs exclude
full rank in the indicated groups.
\[
\begin{array}{l|c}
 G & (|A|,|B|)\\ \hline
 C_4\times C_2\times C_q\times C_r &(8,qr)\\
 C_2^2\times C_s\times C_q\times C_r &(4s,qr)\\
 C_2^3\times C_{q^3} &(q^2,8q)\\
 C_2^2\times C_{q^2}\times C_r &(qr,4q)
\end{array}
\]
\end{proposition}

\begin{lemma}\label{lem:prime-factor}
Let $G=H\times C_{q^k}$ with $q\nmid|H|$ and $k\ge2$.
In a normalized factorization of $G$, if a factor of size $q$
generates $G$, then the other factor is periodic.
\end{lemma}
\begin{proof}
Suppose $|A|=q$ and $\langle A\rangle=G$. By \eqref{eq:project} we can replace $A$ by $\{0\}\times\pi_{C_{q^k}}(A)$, a set of size $q$ containing zero. If $\{0\}\times\pi_{C_{q^k}}(A)$ is periodic, then it is the unique subgroup of order $q$ in $\{0\}\times C_{q^k}$. Its cyclic projection could not generate $C_{q^k}$ since $k\ge2$. Applied Lemma~\ref{lem:graphs} to the new factorization,  $B$ is  periodic.
\end{proof}

\subsection{Characters and Fourier inversion}
A \emph{character} of an abelian group $G$ is a homomorphism
$\chi:G\to\C^\times$. Its values are roots of unity.
The order of $\chi$ is the size of its image. The characters form the  dual group $\widehat G$ under pointwise multiplication. Write $1$ for the
trivial character and call $\chi$ faithful if $\ker\chi=\{0\}$. On $H\times K$ we write $(\chi,\eta)(x,y)=\chi(x)\eta(y)$. A character of $C_m$ is \emph{primitive} if its value at $1$ has order $m$. For $K\le G$ the \emph{annihilator} is
$K^\perp=\{\chi:\chi(x)=1\text{ for all }x\in K\}$.

For complex functions on $G$ the Fourier transform and convolution
are given by
\[
 \widehat f(\chi)=\sum_{x\in G} f(x)\chi(x),\qquad
 (f*g)(x)=\sum_{y\in G} f(y)g(x-y).
\]
The \emph{support} $\supp f$ is the set on which $f$ is nonzero. Its \emph{Fourier support} is $\supp\widehat f$. Write
$\ind_X$ for the indicator of $X$, $\delta_x=\ind_{\{x\}}$, and
$\widehat X=\widehat{\ind_X}$. With our choice of sign and
normalization, Fourier inversion and the convolution identity read
\cite{TV}
\begin{equation}\label{eq:inv}
 f(x)=\frac1{|G|}\sum_{\chi\in\widehat G}
          \widehat f(\chi)\overline{\chi(x)},\qquad
 \widehat{f*g}=\widehat f\,\widehat g .
\end{equation}
Thus $f$ is invariant under $K$ exactly when
$\supp\widehat f\subseteq K^\perp$. For a direct sum $X\oplus Y$
we have $\ind_X*\ind_Y=\ind_{X+Y}$. In particular, for
$|A||B|=|G|$,
\begin{equation}\label{eq:fourier}
 G=A\oplus B\quad\Longleftrightarrow\quad
 \widehat A(\chi)\widehat B(\chi)=0
 \quad\text{for every }\chi\ne1 .
\end{equation}



\subsection{Cyclotomic coefficients and levels}

Let $\zeta_m$ be a root of unity of order $m$. Its minimal polynomial over $\Q$ is the $m$th \emph{cyclotomic polynomial} $\Phi_m$. We take $\zeta_4=\ii=\sqrt{-1}$. The field degree formula for cyclotomic fields \cite{Washington1997} shows that for $q\nmid m$ the polynomial
\[
 \Phi_{q^j}(T)=1+T^n+\cdots+T^{(q-1)n},\qquad n=q^{j-1},
\]
remains irreducible over $\Q(\zeta_m)$. Indeed, adjoining
$\zeta_{q^j}$ to $\Q(\zeta_m)$ gives $\Q(\zeta_{mq^j})$, of relative degree $q^{j-1}(q-1)$.
The following result generalizes \cite[Theorem~3.1]{Amin2011}.

\begin{lemma}\label{lem:highcoef}
Let $n=p^{k-1}$ and fix a primitive $p^k$-th root $\xi$.
If $p\nmid m$ and $c_{i,h}\in\mathbb Q(\zeta_m)$, then
\[
 \sum_{i=0}^{n-1}\sum_{h=0}^{p-1}c_{i,h}\xi^{i+hn}=0
\]
if and only if $c_{i,h}$ is independent of $h$ for each $i$. In a factorization of $C_{p^2}$ into two sets of size $p$, one factor is a coset of $pC_{p^2}$ and the other is a transversal.
\end{lemma}
\begin{proof}
Set $K=\mathbb Q(\zeta_m)$ and $C(T)=\sum_{i=0}^{n-1}\sum_{h=0}^{p-1}c_{i,h}T^{i+hn}$.
Since $p\nmid m$, by $[\mathbb Q(\zeta_m,\zeta_{p^k}):\mathbb Q(\zeta_m)]=p^{k-1}(p-1)$,  the minimal polynomial of $\zeta$ over $K$ is still
\[
\Phi_{p^k}(T)=1+T^n+\cdots+T^{(p-1)n}.
\]
Thus $C(\xi)=0$ if and only if $C(T)=\Phi_{p^k}(T)Q(T)$ for a polynomial $Q\in K[T]$. Since $\deg C<p^k$ and
$\deg\Phi_{p^k}=p^k-n$, we have $\deg Q<n$.
Write $Q(T)=\sum_{i=0}^{n-1}d_iT^i$.
Comparing coefficients in the product
\[
\Phi_{p^k}(T)Q(T)
=\Big(\sum_{h=0}^{p-1}T^{hn}\Big)\Big(\sum_{i=0}^{n-1}d_iT^i\Big)
=\sum_{i=0}^{n-1}\sum_{h=0}^{p-1}d_i\,T^{i+hn}
\]
gives $c_{i,h}=d_i$ for every $h$. Conversely, if the coefficients $c_{i,h}$ are independent of $h$ for each $i$, then
\[
C(T)=\Big(\sum_{i=0}^{n-1}d_iT^i\Big)\Phi_{p^k}(T),
\]
so $C$ is a multiple of $\Phi_{p^k}$. This proves that $\sum_{i=0}^{n-1}\sum_{h=0}^{p-1}c_{i,h}\xi^{i+hn}=0$ if and only if $c_{i,h}$ is independent of $h$ for each $i$.

For its application to a cyclic factorization $C_{p^k}=X\oplus Y$,
evaluate at the character $x\mapsto\xi^x$. At least one of
$\sum_{x\in X}\xi^x$ and $\sum_{y\in Y}\xi^y$ is zero.
The coefficients of the corresponding mask polynomial are zero or one. The criterion shows that membership is constant on every set $\{i,i+n,\ldots,i+(p-1)n\}$. Hence the factor is invariant under translation by $n$.
When $k=2$ and both factors have size $p$, the periodic factor must be exactly one coset of $pC_{p^2}$. Two elements of the other factor cannot lie in the same coset of this subgroup since the difference is a period of the first factor and give two representations. Thus $p$ elements form a transversal.
\end{proof}

For $X\subseteq H\times C_{q^k}$ define the \emph{count polynomial}
\[
 \mathcal M_X(Z)=\sum_{(x,t)\in X} Z^t,\qquad 0\le t<q^k.
\]
We say that \emph{level $\nu$ belongs to $X$} if
$\Phi_{q^\nu}\mid\mathcal M_X$, where $1\le\nu\le k$.
Collecting the powers of $\zeta_{q^\nu}$ by residue class and applying Lemma~\ref{lem:highcoef} gives a counting interpretation. For each residue modulo $q^{\nu-1}$, its $q$ lifts modulo $q^\nu$ contain equally many points of $X$, counted with their $H$-coordinates. For example, at $k=2$ level one equates the totals modulo $q$, whereas level two equates the individual counts within each such class.

\begin{lemma}\label{lem:levels}
Suppose that $H\times C_{q^k}=A\oplus B$ and $q\nmid |H|$. Each level $1\le j\le k$ belongs to exactly one factor. The numbers of levels belonging to $A$ and $B$ are $v_q(|A|)$ and $v_q(|B|)$, respectively.
\end{lemma}
\begin{proof}
Each cyclic coordinate has exactly $|H|$ representations when the
$H$-coordinate varies. Consequently
\begin{equation}\label{eq:eq1}
 \mathcal M_A(Z)\mathcal M_B(Z)
 \equiv |H|\sum_{t=0}^{q^k-1}Z^t \pmod{Z^{q^k}-1}.
\end{equation}
Substitution of $Z=\zeta_{q^\nu}$ shows that each level belongs to
at least one factor. To count the levels, we use evaluation at $1$
as in \cite[Lemma~2.1 and Theorem~B1]{CM}.
If $d_X$ levels belong to $X$, the product of their distinct monic
irreducible polynomials divides $\mathcal M_X$ in $\Z[Z]$.
Since $\Phi_{q^\nu}(1)=q$ and $\mathcal M_X(1)=|X|$, we get $q^{d_X}\mid |X|$.
Hence
\[
 k\le d_A+d_B\le v_q(|A|)+v_q(|B|)=k,
\]
as required.
\end{proof}

\subsection{Slices and common sums}
The \emph{slice} of $X\subseteq H\times T$ at $t\in T$ is
$X_t=\{x\in H:(x,t)\in X\}$. A coordinate is \emph{occupied} if its slice is nonempty. A \emph{fiber} of a map is the inverse image of a point. We write $\sqcup$ for disjoint union.

\begin{lemma}\label{lem:cosets}
Let $X\subseteq H$ be nonempty. Suppose that the union of a nonempty family of subgroup cosets $Y_j$ affinely generates $H$. If $X+Y_j$ is independent of $j$, then $X+Y_j=H$ for every $j$.
\end{lemma}
\begin{proof}
Write $Y_j=c_j+K_j$ and let $R$ be the common sum. For every $j$ we have $R+K_j=X+c_j+K_j=R$, so $K_j\le K=\per(R)$. It follows that for every $j$, $R=R+K=X+c_j+K$. Thus $R+(c_j-c_{j'})=R$, and $c_j-c_{j'}\in K$ for all $j,j'$. All the cosets $Y_j$ lie in a single coset of $K$. Affine generation forces $K=H$, and the nonempty set $R$ must equal $H$.
\end{proof}

For $H\times C_{q^k}=A\oplus B$, with $k\ge1$, put
\begin{equation}\label{eq:slice-notation}
 U=\bigcup_{t\in C_{q^k}}A_t,\qquad
 X_i=\bigcup_{t\equiv i\pmod q}A_t\quad(i\in C_q),\qquad
 Y_j=B_j\quad(j\in C_{q^k}).
\end{equation}
Here $U=\pi_H(A)$ is the projection of $A$ onto $H$.
When $k=1$, we have $X_i=A_i$. The common sum identity in part (\ref{it:slice2}) of
Lemma~\ref{lem:slice} extends the prime order argument in the proof of \cite[Theorem~5.13]{SS}.

\begin{lemma}\label{lem:slice}
Suppose $G=H\times C_{q^k}=A\oplus B$, where $q$ is prime and
$q\nmid |H||A|$. Then the following statements hold.
\begin{enumerate}[(i)]
\item\label{it:slice1} The slices $A_t$ are pairwise disjoint, and
      $H=U\oplus B_j$ for every $j$.
\item\label{it:slice2} For each fixed $i\in C_q$, the direct sum $X_i+B_j$
      is independent of $j$.
\item\label{it:slice3} If all $B_j$ are subgroup cosets, the
      factorization cannot have full rank.
\end{enumerate}
\end{lemma}
\begin{proof}
(\ref{it:slice1}). Since $q\nmid |H||A|$, by the Chinese remainder theorem, we can choose an integer $m$ such that $m\equiv1\pmod{|H||A|}$ and $m\equiv0\pmod{q^k}$. Define a map $\phi$ from $G$ to $G$ such that $\phi(a, b)=(ma, mb)$ for any $a\in H, b\in C_{q^k}$. Since $m\equiv 1\pmod{|H|}$ and $m\equiv 0\pmod{q^k}$, $ma=a$ in $H$ and $mb=0$ in $C_{q^k}$. Thus $\phi(a,b)=(a,0)$ is one-to-one on $A$. Set $A'=\phi(A)=\{(mh,mt):(h,t)\in A\}=\{(h,0):(h,t)\in A\}$. Since $\phi$ is one-to-one, by \cite[Theorem~3.17]{SS}, $G=A\oplus B=A'\oplus B$.
Note that $A'=\{(h,0):(h,t)\in A\}=\cup_tA_t\times\{0\}$. Since $\phi$ is injective, $A_t$ are pairwise disjoint.

Fix a $j\in C_{q^k}$. Every element $(h,j)\in H\times\{j\}$ has a unique representation as $G=A'\oplus B$. Since $A'=U\times \{0\}$, Thus for any $h\in H$, there is a unique expression $h=u+b$ with $u\in U$ and $b\in B_j$. This proves $H=U\oplus B_j$ for every $j$.

(\ref{it:slice2}).
Fix $z\in H$. By (\ref{it:slice1}), for each $j\in C_{q^k}$ there is a unique decomposition $z=u_j+b_j$ with $u_j\in U$, $b_j\in B_j$. There is also a unique $t_j$ such that $u_j\in A_{x_j}$. For any $\tau\in C_{q^k}$ with $\nu\equiv 1\pmod{|H||A|}$ and $\nu\equiv \tau\pmod{q^k}$. By \eqref{eq:dilation},
replacing $(x,t)\in A$ by $(x,\tau t)$ preserves the factorization.
The map
\[
 j\longmapsto j+\tau t_j
\]
must therefore be injective. A collision would give two different
representations with first coordinate $z$.

If $t_j\not\equiv t_{j'}\pmod q$, then $t_j-t_{j'}$ is a unit
modulo $q^k$. Taking $\tau=(j'-j)(t_j-t_{j'})^{-1}$ would give
a collision. Thus the residue of $t_j$ modulo $q$ depends only
on $z$. Denote it by $\rho(z)$. We obtain
\begin{equation}\label{eq:common}
 X_i\oplus Y_j=\{z\in H:\rho(z)=i\},\qquad
 H=\bigsqcup_{i\in C_q}(X_i+Y_j).
\end{equation}

(\ref{it:slice3}).
Under full rank the projection $\bigcup_j Y_j$ of $B$ affinely generates $H$. By Lemma~\ref{lem:cosets} and \eqref{eq:common}, every nonempty $X_i$ satisfies  $X_i+Y_j=H$. At least two $X_i$ are nonempty, since otherwise $A$ projects into one coset of $qC_{q^k}$. The two sums cannot both equal $H$ in the disjoint union \eqref{eq:common}.
\end{proof}

In $\F_p^d$ a line or a plane is a translate of a subspace of dimension one or two, respectively. Two distinct points determine the direction spanned by their difference. For $p=2$ the unique nonzero vector in that direction is the only nonzero period of the pair. We sometimes specify a direction by this vector.

\begin{lemma}\label{lem:separate}
Suppose $f(u,v)=g_1(u)+g_2(v)$ on a Cartesian product, with
$|f(u,v)|=1$ everywhere.
\begin{enumerate}[(i)]
\item\label{it:separatea} If the range contains no pair of opposite points, or has at most two elements, then $f$ depends on at most one variable.
\item\label{it:separateb} If the values of $f$ are fourth roots of unity and $f^2$ depends on at most one variable, then so does $f$.
\end{enumerate}
\end{lemma}

\begin{proof}
(\ref{it:separatea}).
Suppose that $f$ depends on both variables. Then we can choose $u_1,u_2$ and $v_1,v_2$ such that $a=g_1(u_2)-g_1(u_1)\ne0$ and $b=g_2(v_2)-g_2(v_1)\ne0$, and put $z=g_1(u_1)+g_2(v_1)$.  Then four values of $f(u_1, v_1)$, $f(u_1, v_2)$, $f(u_2, v_1)$ and $f(u_2, v_2)$  are
$z,z+a,z+b,z+a+b$, all of modulus one. Subtracting the equations for their squared moduli gives
\[
\operatorname{Re}(z\overline a)=-|a|^2/2,\qquad
\operatorname{Re}(z\overline b)=-|b|^2/2,
\qquad \operatorname{Re}(a\overline b)=0.
\]
The nonzero vectors $a,b$ are perpendicular in the real plane $\C$. The first two equalities therefore determine $z$ uniquely,
and give $z=-(a+b)/2$. The four values are distinct and form a rectangle with center zero. Opposite vertices are negatives of one another. Thus dependence on both variables forces at least four values and an opposite pair, proving (\ref{it:separatea}).

(\ref{it:separateb}). If the values are fourth roots of unity, these four distinct vertices must be $1,\ii,-1,-\ii$. The edges in the $u$- and $v$-directions join adjacent vertices of this square, whose squares are different. In particular, changing $u$ with $v$ fixed changes $f^2$, and changing $v$ with $u$ fixed also
changes $f^2$. This contradicts the assumption that $f^2$ depends on at most one variable. Hence $f$ itself depends on at most one.
\end{proof}

\section{Common sums and choices of slices}\label{sec:slice}

\subsection{A factor of size four}
In Lemma~\ref{lem:slice}, a singleton $X_i$ forces all the $Y_j$ to coincide. For a factor of size four, the only way to occupy at least two slices without a singleton is to split into two pairs. The two pair differences then impose a restriction on the distribution of each $Y_j$.

\begin{proposition}\label{prop:four}
Let $H$ have the \ReD\ property and let $q$ be an odd prime with $q\nmid|H|$. No factorization of $H\times C_q$ with a four-element factor has full rank.
\end{proposition}
\begin{proof}
Suppose that $H\times C_q=A\oplus B$ has full rank, with $|A|=4$. Since $q\nmid |H|$ and $H\times C_q$ has a factor of size four, the prime $q$ is odd. Let $X_i,Y_j\subseteq H$ be the cyclic slices, and set $U=\cup_iX_i$. Lemma~\ref{lem:slice} gives disjoint slices $X_i$ of $A$ for $i\in C_q$ such that for every $j\in C_q$ we have $H=U\oplus Y_j$, and the sum $X_i+Y_j$ is independent of $j$. The sets $U$ and $\cup_jY_j$ generate $H$. If all $Y_j$ coincided, then $H=U\oplus Y_0$ has full rank. This is impossible since $|H|\ge4$ and $H$ has the \ReD\ property. In particular no $X_i$ is a singleton since a singleton could be cancelled from the common sum. At least two slices are occupied, so they are pairs, write as $\{0,\delta_1\}$ and $\{c,c+\delta_2\}$.

Put $K=\langle \delta_1,\delta_2\rangle$ and $\gamma=c+K$. The quotient $H/K$ is generated by $\gamma$. For $f_j=\ind_{Y_j}-\ind_{Y_0}$, directness of the two common sums gives
\[
f_j(x-\delta_1)=-f_j(x)=f_j(x-\delta_2),
\]
for $x\in H$. For each pair $X_i$, the identity $X_i\oplus Y_j=X_i\oplus Y_0$ gives $\ind_{X_i}*f_j=0$. Evaluate this convolution at $x$ for $\{0,\delta_1\}$ and at $x+c$ for $\{c,c+\delta_2\}$. It follows that $|f_j|$ is constant on each $K$-coset $v$. If this constant is zero, then $Y_j$ and $Y_0$ agree on $v$. If the constant is one, then translation by $\delta_1$ interchanges the two signs, so $Y_j$ and $Y_0$ each occupy half of $v$. Consequently
\[
|Y_j\cap v|=\mathcal N_{Y_0}(v):=|Y_0\cap v|,
\]
for $j\in C_q$ and $v\in H/K$,
and $\mathcal N_{Y_0}(v)=|K|/2$ for at least one $v$, since some $Y_j\ne Y_0$.

Count the representations of points of $v$ in $H=U\oplus Y_0$. The first pair uses points of $Y_0$ in $v$, and the second pair uses points of $Y_0$ in $v-\gamma$. Thus
\begin{equation}\label{eq:half}
2\mathcal N_{Y_0}(v)+2\mathcal N_{Y_0}(v-\gamma)=|K|.
\end{equation}
Starting from a coset with count $|K|/2$, \eqref{eq:half} forces the counts to alternate between $|K|/2$ and zero around $H/K$. Hence $|H/K|$ is even. Since $0\in Y_0$, the count at $K$ is positive. Every $Y_j$ therefore projects into the index-two subgroup $\langle2\gamma\rangle$ of $H/K$. This contradicts generation of $H$ by $\bigcup_jY_j$.
\end{proof}

\subsection{Reduction modulo the highest power}
When $q$ divides both factor sizes, the multiplier in
Lemma~\ref{lem:slice} cannot be chosen freely. For instance, setting $t=0$ makes that multiplier divisible by $q$. We keep the residue modulo $q^{k-1}$ and vary only the last digit. 

We now let $q$ be an odd prime, $k\ge2$, $n=q^{k-1}$ and
$q\nmid |H|$. In $H\times C_{q^k}=A\oplus B$ write the cyclic coordinate as $i+hn$, where $0\le i<n$ and $h\in C_q$. We call $i$ the \emph{low residue} and $h$ the \emph{highest digit}. The notation for the two
factors is
\begin{equation}\label{eq:digits}
\begin{aligned}
 A_{i,h}&=\{x\in H:(x,i+hn)\in A\},&
 U_i&=\bigcup_{h\in C_q}A_{i,h},&
 m_i&=\sum_{h\in C_q}|A_{i,h}|,\\
 B_{j,\ell}&=\{x\in H:(x,j+\ell n)\in B\},&&&
 b_j&=|B_{j,\ell}|.
\end{aligned}
\end{equation}
Level $k$ makes $b_j$ independent of $\ell$. The count $m_i$ includes multiplicities until disjointness has been proved. For $\lambda=(\lambda_j)_{j\in C_n}\in C_q^{C_n}$ set
\begin{equation}\label{eq:choice}
 A^-=\bigcup_{i\in C_n} U_i\times\{i\},\qquad
 B^\lambda=\bigcup_{j\in C_n} B_{j,\lambda_j}\times\{j\}
 \quad\text{in }H\times C_n.
\end{equation}
Thus $A^-$ is the image of $A$ under reduction, while $B^\lambda$ uses one slice of $B$ at each low residue.

For each $z\in C_n$, the $q$ cyclic coordinates that reduce to
$z$ account for $q|H|$ target points. There are $m_i$ choices
for the first summand at residue $i$ and $qb_{z-i}$ choices for
the second. Dividing the count of representations by $q$ gives
\begin{equation}\label{eq:counts}
 \sum_{i\in C_n}m_i b_{z-i}=|H|.
\end{equation}
for $z\in C_n$.

Fix
$\chi\in\widehat H$ and let $\eta$ be a primitive character of
$C_{q^k}$. For $X=A$ or $B$, the coefficients
$\widehat{X_{i,h}}(\chi)$ lie in $\Q(\zeta_{\exp H})$.
Since $q\nmid\exp H$, Lemma~\ref{lem:highcoef} gives
\begin{equation}\label{eq:digit-zero}
 \widehat X(\chi,\eta)=0
 \quad\Longleftrightarrow\quad
 \widehat{X_{i,h}}(\chi)\ \text{is independent of $h$ for every $i$}.
\end{equation}
By \eqref{eq:fourier} at least one factor satisfies the right-hand
condition for each fixed $\chi$.


\begin{lemma}\label{lem:single}
If $m_i=1$ for some $i$, then $(0,n)$ is a period of $B$.
\end{lemma}
\begin{proof}
For any $\chi\in\widehat H$ exactly one of
$\widehat{A_{i,h}}(\chi)$ is nonzero at that residue. Hence
$\widehat A(\chi,\eta)\ne0$ for a primitive cyclic character $\eta$
by Lemma \ref{lem:highcoef}, with $m=\exp H$.  Using Eq~\eqref{eq:fourier}
and Lemma \ref{lem:highcoef}, $\widehat{B_{j,\ell}}(\chi)$ independent of
$\ell$ for every $j,\chi$. This holds for every $\chi$, so Fourier
inversion on $H$ gives that $B_{j,\ell}$ equal for fixed $j$. Translation by $(0,n)$ cycles through these slices, proving the result.
\end{proof}

\begin{lemma}\label{lem:top}
Suppose either that $m_i<q$ for all $i$, or that $\exp H$ divides four and every $m_i$ is even and less than $2q$. Then the following statements hold.
\begin{enumerate}[(i)]
\item\label{it:top1} For each $i,h,j$, the convolution
$\ind_{A_{i,h}}*\ind_{B_{j,\ell}}$ is independent of $\ell$.
\item\label{it:top2} For each $i$ the sets $A_{i,h}$ are pairwise disjoint, and
$H\times C_n=A^-\oplus B^\lambda$ for every choice of $\lambda$.
\item \label{it:top3}If some $A_{i,h}$ is a singleton, $(0,n)$ is a period of $B$.
If two slices at the same low residue of $B$ differ by replacing
$x$ with $y$, then $(x-y,0)$ is a period of $A$.
\end{enumerate}
\end{lemma}
\begin{proof}
(\ref{it:top1}). Fix $\chi\in\widehat H$. Suppose first that, for some $j$, the number $\widehat{B_{j,\ell}}(\chi)$ is not constant in $\ell$. For any primitive $q^k$th root $\xi$, the mixed character sum of $B$ is
\[ \sum_{j=0}^{n-1}\sum_{\ell\in C_q}
\widehat{B_{j,\ell}}(\chi)\xi^{j+\ell n}. \]
The coefficients belong to the cyclotomic field generated by the values of $\chi$, and the order of $\chi$ is coprime to $q$. By Lemma~\ref{lem:highcoef}, this sum cannot vanish when one of the coefficient lists varies with $\ell$. Thus the factorization identity forces the corresponding mixed character sum of $A$ to vanish. Applying the same coefficient criterion to $A$ gives
\[
\widehat{A_{i,h}}(\chi)=\alpha_i
\]
for all $h\in C_q$.

If $m_i<q$, then at least one slice is empty and $\alpha_i=0$. Under the second
hypothesis, the character values are fourth roots of unity.
In the ring $\Z[\ii]=\{a+b\ii:a,b\in\Z\}$ the additive map
$a+b\ii\mapsto a+b\bmod 2$ sends each of them to $1$. Hence all $|A_{i,h}|$ have the same parity.
Since $q$ is odd and $m_i$ is even, all these sizes are even.
The bound $m_i<2q$ again gives an empty slice and $\alpha_i=0$.
Thus for $\chi$, either
$\widehat{B_{j,\ell}}(\chi)$ is independent of $\ell$ for every $j$, or
all the coefficients $\widehat{A_{i,h}}(\chi)$ vanish. In either
case the product
$\widehat{A_{i,h}}(\chi)\widehat{B_{j,\ell}}(\chi)$ is independent
of $\ell$. This proves (\ref{it:top1}) by Fourier inversion.

(\ref{it:top2}). Fix a target coordinate $z+tn$ with $z\in C_n$ and $t\in C_q$. For $j=z-i$ in $C_n$, let
$c(i,j)=(i+j-z)/n$ be the carry, using the chosen representatives.
The digit of $B$ paired with $h$ is $t-h-c(i,j)$ modulo $q$.
By part~(\ref{it:top1}) we may replace this digit by $\lambda_j$, so for $z\in C_n$
\begin{equation}\label{eq:select}
 \sum_{i\in C_n}\sum_{h\in C_q}
 \ind_{A_{i,h}}*\ind_{B_{z-i,\lambda_{z-i}}}=1_H.
\end{equation}
If $x\in A_{i,h}\cap A_{i,h'}$ with $h\ne h'$, choose any
$y\in B_{j,\ell}$ and set $\lambda_j=\ell$. At $z=i+j$ the sum at
$x+y$ is at least two. Thus the slices are disjoint, and summing
over $h$ in~\eqref{eq:select} gives part (\ref{it:top2}).

(\ref{it:top3}). If $A_{i,h}=\{x\}$, then,  by part (\ref{it:top1}), $x+B_{j,\ell}$ independent
of $\ell$ for all $j$. Cancelling $x$ gives $B+(0,n)=B$. Therefore $(0,n)$ is a period of $B$. For the second assertion,  Subtract the convolutions with the two slices of $B$. For every $i,h$ and $z\in H$ this gives
\[
 0=\bigl(\ind_{A_{i,h}}*({\bf 1}_x-{\bf 1}_y)\bigr)(z)
   =\ind_{A_{i,h}}(z-x)-\ind_{A_{i,h}}(z-y).
\]
Thus $A_{i,h}+(x-y)=A_{i,h}$ for each individual slice. This holds for every $i,h$. Therefore $A+(x-y,0)=A$. Thus $(x-y,0)$ is a period of $A$.
\end{proof}

\begin{remark}\label{rem:lift}
For $w\in H$, the element $(w,0)$ preserves $B$ if and only if it preserves $B^\lambda$ for every $\lambda$. Indeed, each $B_{j,\ell}$ occurs in some choice, and translation by $(w,0)$ fixes the cyclic coordinate. For instance, suppose $H$ is an elementary abelian $2$-group and each choice consists of pairs of a common direction. If at least two low residues are occupied, changing a single digit leaves a pair at another residue fixed. Its unique nonzero period determines the direction in both choices. Successive changes then give one period for all choices.

For $A^-$ a pure period need only preserve each union $U_i$. If at most one $A_{i,h}$ is nonempty for each $i$, then the period preserves the individual slices and hence lifts to $A$.
\end{remark}

Lemma~\ref{lem:variation} requires no bound on $m_i$.

\begin{lemma}\label{lem:variation}
Suppose that for each occupied $j$ all $B_{j,\ell}$ are singletons $\{x_{j,\ell}\}$. Set
\[
 W=\langle x_{j,\ell}-x_{j,\ell'}:
      b_j>0,\ \ell,\ell'\in C_q\rangle\le H.
\]
Then every difference $\ind_{A_{i,h}}-\ind_{A_{i,h'}}$ is invariant under translation by $W$.
\end{lemma}
\begin{proof}
If $\chi$ is nontrivial on $W$, then $\chi(x_{j,\ell})$ varies with $l$ for some $j$. These values are precisely $\widehat{B_{j,\ell}}(\chi)$. For a primitive character $\eta$ of $C_{q^k}$, Lemma~\ref{lem:highcoef} gives $\widehat B(\chi,\eta)\ne0$. Hence $\widehat A(\chi,\eta)=0$,
and applied Lemma~\ref{lem:highcoef} to $A$ gives
\[ \widehat{A_{i,h}}(\chi)-\widehat{A_{i,h'}}(\chi)=0,
\]
for all $i,h,h'$. The transform of the difference of the indicators is supported in $W^\perp$, proving the claim by \eqref{eq:inv}.
\end{proof}

\section{Noncyclic primary components at odd primes}\label{sec:odd}

For the rest of the paper, we normalize each full rank
factorization under consideration by translating the factors separately. Both factors then generate the ambient group. In particular, each has at least three elements if the group is noncyclic. For every group in Proposition~\ref{prop:types},
Lemma~\ref{thm:aperiodic} also rules out a nonzero period of either factor.

%
%

\subsection{Complements of size three}
We record the following elementary observation, whose proof
is included for completeness.
\begin{lemma}\label{lem:three-factor}
Let $P=\F_3^2$.
\begin{enumerate}[(i)]
\item\label{it:missing-direction}
If $U$ is a noncollinear triple in $P$, then every complement of $U$ in $P$ is a line. All these lines have the same direction.
\item\label{it:three-factor}
Suppose $3\nmid |T|$ and $P\times T$ satisfies \eqref{eq:hyp}. No full rank factorization of $P\times T$ has a factor of size three.
\end{enumerate}
\end{lemma}

\begin{proof}
(\ref{it:missing-direction})
The eight nonzero vectors of $P$ form four directions, two vectors per direction. The three sides of the triangle with vertex set $U$ determine three distinct directions. The difference set $U-U$ contains both nonzero vectors in each of these directions. If $P=U\oplus Y$, then $(U-U)\cap(Y-Y)=\{0\}$. Thus all nonzero differences of $Y$ lie in the fourth direction, say $L$. Since $|Y|=|L|=3$, the set $Y$ is a coset of $L$.

(\ref{it:three-factor})
Suppose $P\times T=A\oplus B$ has full rank and $|A|=3$. Let $U$ be the projection of $A$ onto $P$. Since $3\nmid |T|$, by \eqref{eq:project}  replacing $A$ by $U\times\{0\}$ preserves the factorization
and the size of $A$. Since $U$ affinely spans $P$, it is a noncollinear triple. For every $t\in T$ we have $P=U\oplus B_t$. By part~(\ref{it:missing-direction}), all the slices $B_t$ are cosets of the same subgroup $L$ of order three. Hence $L\times\{0\}\le\per(B)$, contrary to Lemma~\ref{thm:aperiodic}.
\end{proof}

%

When a triple occurs as a slice of a larger factor, the triple need not generate the group in which it lies. We use the common sums in Lemma~\ref{lem:slice} to compare the cosets occupied by the slices.

\begin{lemma}\label{lem:triple}
Let $H\times C_q$ be a finite abelian group with a factorization $H\times C_q=A\oplus B$.
Suppose that $|Y_j|=3$ for every $j$, and that there are subgroups $K\le J<H$ such that $|K|=|J/K|=3$, $[H:J]$ is prime. If $K\le \operatorname{Per}(U)$ and each $Y_j$ is contained in a single $J$-coset, then the factorization cannot have full rank.
\end{lemma}
\begin{proof}
Suppose, for a contradiction, that the the factorization $H\times C_q=A\oplus B$ from which $U$ and the sets $Y_j$ arise has full rank. Put $L=H/J$, $p=|L|$. The image of $Y_j$ modulo $K$ has three points by $G/K=\pi(A)\oplus\pi(B)$, so it is a full coset of $J/K$. Consequently $U/K$ is a transversal of $J/K$ in
$H/K$. Indeed, if $Y_j/K$ is the translate of $J/K$ by $a+K$, then the translates of this coset by the elements of $U/K$ partition $H/K$. Consequently $U/K$ contains one representative of each $J/K$-coset. Since $U$ is $K$-periodic, each $v\in L$ meets $U$ in exactly three points, forming one $K$-coset.

Let $\varpi:H\to H/J$ be the quotient map and write
$\varpi(Y_j)=\{\gamma_j\}$. We can take $\gamma_0=0$. Since
$\cup_jY_j$ generates $H$, some $\gamma_{j_*}$ is nonzero. The index $p=[H:J]$ is prime, so $\gamma_{j_*}$ generates $H/J$. For $v\in H/J$ put $\mathcal N_{X_i}(v)=|X_i\cap\pi^{-1}(v)|$. Counting the
points of $X_i+Y_j=X_i+Y_0$ in $\varpi^{-1}(v)$ gives
\[
 3\mathcal N_{X_i}(v-\gamma_j)=3\mathcal N_{X_i}(v).
\]
Taking $j=j_*$ shows that each $\mathcal N_{X_i}$ is constant. The constants sum to three, and at least two are positive since $A$ generates the $C_q$-coordinate. Hence some $\mathcal N_{X_i}$ is identically one.

Fix an index $i$ and denote the unique point of $X_i\cap\pi^{-1}(v)$ by $x_v$. Restricting $X_i+Y_j=X_i+Y_0$ to $\pi^{-1}(v)$ now give \begin{equation}\label{eq:triple}
 x_{v-\gamma_j}+Y_j=x_v+Y_0,
\end{equation}
for $v\in L$. All $Y_j$ are translates of $Y_0$. If $Y_0$ is periodic they are subgroup cosets, contrary to part (\ref{it:slice3}) of Lemma~\ref{lem:slice}. Otherwise
the translating element from $Y_0$ to $Y_{j_*}$ is unique. By \eqref{eq:triple} it equals $\delta=x_v-x_{v-\gamma_{j_*}}$ for every $v$. Writing $\gamma=\gamma_{j_*}$, successive applications give $x_{t\gamma}=x_0+t\delta$ for $0\le t\le p$. Since $p \gamma=0$, we have $p\delta=0$, and $\delta+J=\gamma\ne0$ gives $\ord(\delta)=p $.
Thus $\{x_v:v\in L\}$ is the coset $x_0+\langle \delta\rangle$. Its image modulo $K$ equals $U/K$, a coset of size $p$ containing zero in a group of order $3p$. This contradicts generation by $U$.
\end{proof}

\begin{proposition}\label{prop:oddprime}
For distinct primes $p,q$, the group $C_p^2\times C_q$ has
the \ReD\ property. So do $C_3^3\times C_q$ and
$(C_9\times C_3)\times C_q$ for every prime $u\ne3$.
\end{proposition}
\begin{proof}
Let $P$ denote $C_p^2$, $C_3^3$ or $C_9\times C_3$. Suppose $P\times C_q=A\oplus B$ has full rank. Since $q$ occurs to the first power in $|P\times C_q|$, exactly one of $|A|,|B|$ is coprime to $q$. Call that factor $A$ and apply Lemma~\ref{lem:slice} with $H=P$ and $k=1$. The projection $U$ of $A$ generates $P$, $|U|=|A|$ and $P=U\oplus Y_j$ for all $j$. If $U=P$ the complements are singletons, which is impossible by part (\ref{it:slice3}) of Lemma~\ref{lem:slice}. For $P=C_p^2$ the only remaining size is $p$, since $U$ generates $P$ and its size divides $p^2$. If $U$ has a nonzero period, the subgroup generated by that period has order dividing $p$. Thus $U$ is one coset of a subgroup of order $p$, contradicting affine generation. Now $P$ is a \Ha\ group by \eqref{eq:list}.  Thus each $Y_j$ must be periodic in $P=U\oplus Y_j$. Since $|Y_j|=p$, each is a coset, contrary to part (\ref{it:slice3}) of Lemma~\ref{lem:slice}.

For $|P|=27$ the remaining sizes of $U$ are three and nine.
In the former case $A$ occupies at least two $C_q$-slices, one of which is a singleton. Cancelling its unique point from the common sums gives $Y_j=Y_0$ for every $j$. Then $P=U\oplus Y_0$ has full rank, this is impossible since $P$ is a \Ha\ group. If $|U|=9$, every $Y_j$ is a triple. An aperiodic $U$  forces all $Y_j$ to be subgroup cosets. Choose $K\le\per(U)$ of order three.

Apply $G/K=\pi(A)\oplus\pi(B)$ separately to $P=U\oplus Y_j$ for each $j$. Writing $\pi:P\to P/K$, we have
\[
 P/K=\pi(U)\oplus\pi(Y_j), \qquad
 |\pi(U)|=|\pi(Y_j)|=3,\qquad |P/K|=9 .
\]
The quotient depends on $P$ and on $K$. If $P=C_3^3$ it is
$C_3^2$. If $P=C_9\times C_3$, it is $C_3^2$ when $K=3P$
and $C_9$ otherwise. Indeed, the image of an element of order nine still has order nine precisely when $K\ne3P$.

In $C_3^2$ the generating triple $\pi(U)$ is noncollinear.
By part (\ref{it:missing-direction}) of Lemma~\ref{lem:three-factor},
all the $\pi(Y_j)$ are cosets of a fixed subgroup $L$ of order
three. If $P/K\cong C_9$, the generating triple $\pi(U)$ is
aperiodic, since it contains zero and cannot be the subgroup of
order three. The \Ha\ $2$-property of $C_9$ forces each $\pi(Y_j)$
to be a coset of its unique subgroup $L$ of order three.
In either case $J=\pi^{-1}(L)$ satisfies $|J/K|=[P:J]=3$, and
each $Y_j$ lies in a single $J$-coset. Lemma~\ref{lem:triple}
with $H=P$ rules out full rank.
\end{proof}


\begin{proposition}\label{prop:distinct}
For distinct primes $q,r$ different from $3$,
$C_3^2\times C_q\times C_r$ has the \ReD\ property.
\end{proposition}
\begin{proof}
Write $P=C_3^2$ and suppose $P\times C_q\times C_r=A\oplus B$ has full rank. If one size is coprime to three, it is $1,q,r$ or $q r$, all impossible by generation or Corollary~\ref{cor:sizes}. Thus each factor size is divisible by three exactly once. If $q$ and $r$ divided the same size, the other is three, which contradicts part ~(\ref{it:three-factor}) of Lemma~\ref{lem:three-factor} $T=C_r\times C_q$. We may take $|A|=3r$ and $|B|=3q$.

Replace the $C_q$-coordinate of $A$ and the $C_r$-coordinate
of $B$ by zero, leaving all other coordinates unchanged.
These two projections preserve the factorization and the factor sizes by \eqref{eq:project}. Write the projected factors as
\[
 A'=\bigcup_{v\in C_r} S_{A,v}\times\{v\}\times\{0\},\qquad
 B'=\bigcup_{j\in C_q} S_{B,j}\times\{0\}\times\{j\}.
\]
Unique representation at coordinates $(v,j)$ gives
$P=S_{A,v}\oplus S_{B,j}$ for all $v,j$. The identity
$|S_{A,v}|\,|S_{B,j}|=9$ makes the sizes constant in each family. Since $|A'|=3r$ and $|B'|=3q$, all these sets are triples. If some $S_{A,v}$ is noncollinear, then every $S_{B,j}$ is a line by part (\ref{it:missing-direction}) of Lemma~\ref{lem:three-factor}. Exchanging the factors and the primes in that case, we may assume that every $S_{A,v}$ is a line.

%

Now return to the original factorization. Apply Lemma~\ref{lem:slice} along
$C_q$ with
\[
 H=P\times C_r,\qquad U=\bigcup_{v\in C_r} S_{A,v}\times\{v\},\qquad
 Y_j=\{(x,v):(x,v,j)\in B\}.
\]
Thus $H=U\oplus Y_j$ with $|U|=3r$ and $|Y_j|=3$.
If $U$ is aperiodic, the \Ha\ $2$-property of $H$ makes every $Y_j$ a periodic triple, hence a coset. This contradicts part (\ref{it:slice3}) of Lemma \ref{lem:slice}.

A period of $U$ with nonzero $C_r$-coordinate gives a nonzero pure $C_r$-period. Since $r$ is prime, all $S_{A,v}$
coincide, putting the projection of $A$ onto $P$ to a line.
Thus $U$ has a period subgroup $K\le P$ of order three. Moreover, we have
\[
 H/K=(U/K)\oplus(Y_j/K)\cong C_3\times C_r,\qquad
 |U/K|=r,\quad |Y_j/K|=3.
\]
The generating $r$-element set $U/K$ contains zero and is
aperiodic, since a periodic set of prime size is a coset.
The quotient is a \Ha\ group, so each $Y_j/K$ is a coset of
the unique subgroup of order three. Its inverse image is
$J=P\times\{0\}$. Hence $|J/K|=3$ and $[H:J]=r$, and
Lemma~\ref{lem:triple} gives the contradiction.
\end{proof}

\subsection{A cyclic component of order $q^2$ for $q\geq 5$}

\begin{proposition}\label{prop:repeat}
For every prime $q\ge5$, the group $C_3^2\times C_{q^2}$ has the \ReD\ property.
\end{proposition}
\begin{proof}
Set $P=\F_3^2$. Since $C_{q^2}$ cannot be written as
$C_q\times C_q$, the two projections used for distinct primes are no longer available. The smaller size divides $9q^2$ and is at most $3q$, so it belongs to $\{1,3,9,q,3q\}$. By propositions ~\ref{prop:oddprime} and \ref{prop:distinct}, size cannot be three, and sizes $q$ and $9$ are impossible by Corollary~\ref{cor:sizes}, since the complement of a factor with nine elements has size $q^2$. Thus both sizes must be $3q$.

In Proposition~\ref{prop:distinct} we set the $C_q$-coordinate of one factor and the $C_r$-coordinate of the other equal to zero. The group $C_{q^2}$ has no direct factor of order $q$, so we reduce its cyclic coordinate modulo $q$. By Lemma~\ref{lem:levels}, we can label the factors $A,B$ so that level one belongs to $A$ and level two to $B$. In the notation of \eqref{eq:digits}, the level conditions give, $m_i=3<q$ for every $i$ and
$\sum_j b_j=3$. At least two $b_j$ are positive since $B$
generates the cyclic component. Lemma~\ref{lem:top} gives
\[
 P\times C_q=A^-\oplus B^\lambda,\qquad |U_i|=3,\qquad
 |B^\lambda|=3.
\]

Apply Lemma~\ref{lem:slice} to the reduced factorization with $B^\lambda$ first since $q\nmid |B^\lambda|$. Write $B_{j_0,\lambda_{j_0}}=\{x\}$. By part (\ref{it:slice2}) of  Lemma~\ref{lem:slice}, for $i\in C_q$,  $\{x\}+U_i=\{x\}+U_0$, so all $U_i$ are equal. Their common value $U$ generates $P$ and contains zero, hence is noncollinear. By part (\ref{it:slice1}) of Lemma~\ref{lem:slice}, the projection of $B^\lambda$ onto $P$ complements $U_0$. Thus all these projections
are lines of the same direction by part (\ref{it:missing-direction}) of Lemma~\ref{lem:three-factor}.

Changing one digit of $\lambda$ leaves a point in another occupied slice fixed. The two parallel lines containing this point coincide. Any two choices are connected by successive changes of one digit, so all the projections coincide. Every point of every $B_{j,\ell}$ occurs in a choice with $\lambda_j=\ell$. The projection of $B$ onto $P$ therefore lies in one line, contradicting full rank.
\end{proof}

\subsection{The two groups of order 36}
For $C_3^2\times C_4$, the reduction in Proposition~\ref{prop:repeat} requires $q=2$. Lemma~\ref{lem:top} assumes that $q$ is odd, and the estimate $m_i=3<q$ used in Proposition~\ref{prop:repeat}
also fails at $q=2$. In $C_3^2\times C_2^2$ there is no cyclic component of order four. We treat both groups by writing $G=G_2\times G_3$, where $G_2$ has order four and $G_3=C_3^2$, and working with characters on the two primary components. The correspondence $\theta\mapsto(y\mapsto\zeta_3^{\theta(y)})$ identifies the linear forms $\theta:G_3\to\F_3$ with $\widehat{G_3}$. A line in $\widehat{G_3}$ will mean a one-dimensional subspace.

\begin{lemma}\label{lem:two-lines}
Suppose $f:G_3\to\{1,-1\}$ has Fourier support contained in the union of two lines in $\widehat{G_3}$. Then $f=g\circ\theta$ for a nonzero linear form $\theta:G_3\to\F_3$ and a function $g:\F_3\to\{1,-1\}$.
\end{lemma}
\begin{proof}
Choose two distinct lines covering the support, adding an arbitrary second line if one line suffices. Their generators $\theta_1,\theta_2$ give coordinates on $G_3$. Group the terms of \eqref{eq:inv} by line, assigning the constant term to the first line. Then
\[
f(y)=g_1(\theta_1(y))+g_2(\theta_2(y))
\]
for some $g_1,g_2:\F_3\to\C$. Since $f$ takes at most two values on the unit circle, by part (\ref{it:separatea}) of Lemma~\ref{lem:separate}, $f$ depends on at most one coordinate.
\end{proof}

\begin{proposition}\label{prop:36}
Both $C_4\times C_3^2$ and $C_2^2\times C_3^2$ have the \ReD\ property.
\end{proposition}
\begin{proof}
Let $G=P\times Q$, where $P=C_4$ or $C_2^2$, and suppose that $G=A\oplus B$ has full rank. The smaller size divides $36$ and is at most six. A set of at most two points cannot affinely span $G_3$, and part (\ref{it:three-factor}) of Lemma~\ref{lem:three-factor} applied to
$G_3\times G_2$ with $T=G_2$ excludes size three. It remains to consider the size pairs $(4,9)$ and $(6,6)$.

\smallskip
\textit{Case 1.} The factor sizers are $4$ and $9$.
Take $|A|=4$. When $P=C_4$, the $2$-component is cyclic and
Corollary~\ref{cor:sizes} excludes this size. When $P=C_2^2$, we can take $|A|=|P|$, $|B|=|Q|$ and the orders are coprime. By \cite[Theorem~3.19]{SS}, projection is bijective from $A$ to $P$ and from $B$ to $Q$. Thus $A=\{(x,\phi_A(x)):x\in P\}$ and $B=\{(\phi_B(y),y):y\in Q\}$ for maps $\phi_A:A\to P$ and $\phi_B:B\to Q$. Both images affinely generate their target groups. For a nontrivial $\chi\in\widehat P$, put $f_\chi=\chi\circ \phi_B$. This is a nonconstant sign-valued function. If $\eta\in\supp\widehat f_\chi$, then $\widehat B(\chi,\eta)\ne0$, so $\widehat A(\chi,\eta)=0$. Write $\{x_1,x_2\}=\chi^{-1}(1)$ and $\{z_1,z_2\}=\chi^{-1}(-1)$.
We obtain
\[
 \eta(\phi_A(x_1))+\eta(\phi_A(x_2))=\eta(\phi_A(z_1))+\eta(\phi_A(z_2)).
\]
The two multisets of cube roots agree. Indeed, the three differences of their multiplicities are equal by Lemma~\ref{lem:highcoef} and sum to zero. For at least one of the two matchings $\sigma$, the character $\eta$ annihilates both differences $\phi_A(x_i)-\phi_A(z_{\sigma(i)})$,
$i=1,2$. Neither matching has both differences zero, since $\phi_A(P)$ has least three points. Thus the two possible annihilators are contained in two lines.

By Lemma~\ref{lem:two-lines} write $f_\chi=g_\chi\circ\theta_\chi$. Take two distinct nontrivial characters $\chi_1,\chi_2$ of $C_2^2$. Their kernels are distinct subgroups of order two, hence intersect only at zero. If the forms $\theta_{\chi_1},\theta_{\chi_2}$ are
independent, then we obtain coordinates on $Q$. Each of the two one-variable functions equals $1$ at either one or two arguments. If these numbers are $a_1,a_2$, the product
$f_{\chi_1\chi_2}=f_{\chi_1}f_{\chi_2}$ equals $1$ at
$a_1a_2+(3-a_1)(3-a_2)$ points, either four or five. But a function of one nonzero linear form is constant on fibers of size three. This contradicts Lemma~\ref{lem:two-lines} for $\chi_1\chi_2$. Thus $\theta_{\chi_1}$ and $\theta_{\chi_2}$ have a common kernel $L$ of order three.
For $w\in L$ and every $y\in G_3$, the difference
$\varphi_B(y+w)-\varphi_B(y)$ belongs to
$\ker\chi_1\cap\ker\chi_2=\{0\}$. Hence $\{0\}\times L\le\per(B)$,
contrary to Lemma~\ref{thm:aperiodic}.

\smallskip
\textit{Case~2.} Both factors have size $6$ .
Since $|A|$ and $|B|$ are both divisible by $2$ and $3$, neither of the bijective projections $\phi_A:A\to P$ and $\phi_B:B\to Q$ can occur. After interchanging the factors if necessary, there exists an order-two character $\chi$ of $P$ such that $\widehat A(\chi,1)\ne0$.

For $P=C_2^2$, vanishing at all three nontrivial characters would make the four fiber sizes of $A$ over $P$ equal to $6/4$ by inversion. For $P=C_4$, ~\eqref{eq:fourier} gives a factor, say $A$, whose sum at $(x,y)\mapsto\ii^x$ vanishes. Its four fiber sizes are $a,b,a,b$ with $a+b=3$. Thus $\chi(x)=(-1)^x$ gives $2(a-b)\ne0$. In both groups affine generation excludes $\pm6$ since otherwise the projection lies in one coset of $\ker\chi$.
Hence
\[
 \widehat A(\chi,1)\in\{-4,-2,2,4\}.
\]
For any $\eta\in\widehat Q$, write
$\widehat A(\chi,\eta)=c_0+c_1\zeta+c_2\zeta^2$, grouping by the
value of $\eta$. The integer coefficients sum to $\widehat A(\chi,1)$,
which is not divisible by three. By Lemma~\ref{lem:highcoef} this sum of roots cannot vanish. Hence $\widehat B(\chi,\eta)=0$ for every $\eta$. Inverting in $Q$ gives $\sum_{x:(x,y)\in B}\chi(x)=0$ for $y\in Q$. The occupied fibers have even size, and the projection must contain three noncollinear points. Thus the nonempty
slices are three pairs $Y_0=B_0$, $Y_1=B_u$ and $Y_2=B_v$,
where $u,v$ form a basis of $Q$. Each pair contains one point of each sign.

Put $w=u+v$ and $L=\langle w\rangle$. For $\eta\ne1$ the sum $\widehat B(1,\eta)=2(1+\eta(u)+\eta(v))=0$  if and only if  $\eta(w)=1$, since then $\eta(u)$ and $\eta(v)$ are the two nontrivial cube roots. By~\eqref{eq:fourier} the count function
$y\mapsto|A_y|$ has Fourier support in $L^\perp$. It is constant on each $L$-coset. The three constants sum to two, and two must be positive by affine generation. Translating $A$ gives
\[
 A=\{(a_{i,h},iu+hw): i=0,1,\ h\in C_3\}.
\]
Write $\varepsilon_0=\varepsilon_1=0$ and $\varepsilon_2=1$, so that
$Y_j$ lies over $ju+\varepsilon_j w$. At a target $tu+hw$, with indices taken modulo three, the two possible values of $i$ give
\begin{equation}\label{eq:pairs36}
 P=(a_{0,h-\varepsilon_r}+Y_r)\ \sqcup\
   (a_{1,h-\varepsilon_{r-1}}+Y_{r-1}).
\end{equation}
For $P=C_2^2$, every pair is a coset of an order-two subgroup.
Its complement is the other coset of that subgroup. Thus taking $r=1$ in~\eqref{eq:pairs36} identifies the directions of $Y_1$ and $Y_0$, since translation does not change a direction. Taking $r=2$ identifies those of $Y_2$ and $Y_1$. The resulting nonzero vector preserves all three pairs and hence gives a period of $B$, contrary to Lemma~\ref{thm:aperiodic}.

For $P=C_4$ a pair containing one element of each parity has no nonzero period. We use its position in the cycle. The two signs are the two parities, so $Y_j=\{d_j,d_j+1\}$ with a unique $d_j$. Complementary pairs of this form have starting points differing by two. Substituting
$r=1$ and $r=2$ in ~\eqref{eq:pairs36} gives, respectively,
\[
 a_{0,h}+d_1=a_{1,h}+d_0+2,\qquad
a_{0,h-1}+d_2=a_{1,h}+d_1+2 .
\]
The shift by $-1$ in the second equation comes from
$\varepsilon_2=1$. Solving for $a_{1,h}$ and substituting into
the second equation gives
\[
 a_{1,h}=a_{0,h}+d_1-d_0-2,\qquad
 a_{0,h-1}-a_{0,h}=2d_1-d_0-d_2.
\]
Summing the second equality over $h$ gives $3(2d_1-d_0-d_2)=0$
in $C_4$. Multiplication by three is invertible in $C_4$, so
$a_{0,h-1}=a_{0,h}$. The equation for $a_{1,h}$ then makes both
rows of $A$ constant
in $h$. Now $(0,w)$  is a period of $A$, which finishes the proof.
\end{proof}

\section{A noncyclic 2-component and a coordinate of prime order}
\label{sec:prime}
In this section $q,r,s$ are distinct odd primes. We begin with a fact about two-element complements. If $H=U\oplus\{x,x+\delta\}$,
then translating the partition by $-x$ gives
\begin{equation}\label{eq:flip}
 U+\delta=H\setminus U,\qquad U+2\delta=U.
\end{equation}
In particular, the differences of any two complements of this form are congruent modulo $\per(U)$.

\subsection{One odd prime}
\begin{proposition}\label{prop:one}
Suppose that $P$ is a group in $\{C_2^5,C_4^2,C_4\times C_2^2, C_8\times C_2\}$.
Then $P\times C_q$ has the \ReD\ property.
\end{proposition}
\begin{proof}
Suppose that $P\times C_q=A\oplus B$ is a normalized full rank factorization. We may take $q\nmid |A|$. Write $X_i$ and $Y_j$ for the slices of $A$ and $B$ at $i,j\in C_q$, respectively. By Lemma~\ref{lem:slice}, we have $U=\sqcup_i X_i$, $|U|=|A|$ and $P=U\oplus Y_j$ for $j\in C_q$. Both $U$ and $\bigcup_j Y_j$ generate $P$. Thus $|U|$ is a power
of two, and $|U|>2$ because $P$ is noncyclic. Since $P$ is a \Ha\ group, it has the \ReD\ property, so Proposition~\ref{prop:four} excludes $|U|=4$.
If $|U|=|P|$, every $Y_j$ is a singleton, contrary to part (\ref{it:slice3}) of Lemma~\ref{lem:slice}.

Suppose first that $P=C_2^5$. If $|U|=16$, every $Y_j$ is a pair, hence a subgroup coset. If $|U|=8$, a nonzero period of $U$ gives a four-point generating set containing zero in a quotient isomorphic to $C_2^4$. Three nonzero vectors cannot span that quotient. Thus $U$ is aperiodic. The \Ha\ $2$-property of $P$ forces every four-point complement $Y_j$ to be periodic. Each $Y_j$ is a union of two cosets of a subgroup of order two. In an elementary abelian $2$-group such a union is a coset of the subgroup generated by the
common period and the difference of the two representatives. By  part (\ref{it:slice3}) of Lemma~\ref{lem:slice}, we excludes both sizes of $U$.

In the three groups of order $16$ we have $|U|=8$ and $|Y_j|=2$. Only $C_8\times C_2$ admits a difference $\delta_8$ of order eight. In that event $\langle2\delta_8\rangle=2C_8\times\{0\}$, and \eqref{eq:flip} makes $U$ a union of two cosets of $\langle2\delta_8\rangle$. Their images cannot affinely generate the quotient $C_2^2$. If all differences have order two, the pairs are subgroup cosets, again contradicting part (\ref{it:slice3}) of Lemma~\ref{lem:slice}. Thus there is a pair $\{x,x+\delta\}=Y_j$ with $\ord(\delta)=4$. Translating $B$ by $(-x,-j)$, we may assume that $Y_0=\{0,\delta\}$.

Put $K=\per(U)$. By \eqref{eq:flip}, $2\delta\in K$ and the
difference of each pair belongs to $\delta+K$. The order of $K$ divides $8$ and cannot equal $8$, since $U=K$ fails to
generate $P$. We distinguish the two possible orders of $K$.

\smallskip
\textit{Case~1.} $|K|=2$. In this case, $K=\{0,2\delta\}$. By ~\eqref{eq:flip}, each pair has difference $\delta$ or $-\delta$. Write $Y_j=c_j+\{0,\delta\}$ with $c_0=0$ and put $L=\langle c_j:j\in C_q\rangle$. Choose any nonempty slice $X_i$ of $A$. Then $X_i\subsetneq U$ since $A$ generates $C_q$. The common sum $R=X_i+Y_0=X_i\sqcup(X_i+\delta)$ is a nonempty proper
union of $L$-cosets. The image of $\delta$ generates $P/L$ since $\cup_j Y_j$ generates $P$. Thus $|P/L|$ is two or four.

For $v\in P/L$ put $\mathcal N_{X_i}(v)=|X_i\cap v|$ and $\mathcal N_R(v)=|R\cap v|$.
Then
\[
 \mathcal N_R(v)=\mathcal N_{X_i}(v)+\mathcal N_{X_i}(v-\bar\delta)\in\{0,|L|\}.
\]
If $[P:L]=2$, both cosets have the same count, contradicting $\varnothing\ne R\ne P$. If $[P:L]=4$, then
\[
 \mathcal N_R(0)+\mathcal N_R(2\bar\delta)=|X_i|=\mathcal N_R(\bar\delta)+\mathcal N_R(3\bar\delta).
\]
Since $R$ is nonempty and proper, exactly one summand on each side is positive. Thus $R$ consists of one even coset and one odd coset in the cyclic ordering of $P/L$.
These cosets are consecutive, say $v$ and $v+\bar\delta$.
For $x\in X_i$, both $x$ and $x+\delta$ belong to $R$, so $X_i\subseteq v$. Since $2|X_i|=|R|=2|L|$, we have $X_i=v$.
The period $2\delta$ of $U$ now gives $U=X_i\sqcup(X_i+2\delta)$ by cardinality. This is a coset of the proper subgroup $L+\langle2\delta\rangle$,
contrary to affine generation.

\smallskip
\textit{Case~2.} The image of $U$ in $P/K$ consists of zero and a generator, so $P/K\simeq C_4$. In coordinates in which the image is $\{0,1\}$, the only shift carrying $\{0,1\}$ onto its complement is $2$. By \eqref{eq:flip}, each $Y_j$ projects onto $\{0,2\}$ or $\{1,3\}$. Since $\bigcup_jY_j$ generates $P$, some $Y_{j_*}$ projects onto $\{1,3\}$. Choose $c$ to be the point of $Y_{j_*}$ over $1$. Then $U=K\sqcup(c+K)$, $\delta=2c+\kappa$, and $Y_{j_*}=\{c,3c+\kappa_*\}$ for $\kappa,\kappa_*\in K$.

For each $i$ write $X_i=X_i^{(0)}\sqcup(c+X_i^{(1)})$ with $X_i^{(0)},X_i^{(1)}\subseteq K$. Table~(\ref{tab:sumsets}) records the two sums in each coset of $K$. In the column for $K$ the term $4c$ in the second sum comes from
adding $3c+\kappa_*$ to $c+X_i^{(1)}$.
\begin{table}[htbp]
\centering
\begin{tabular}{@{}lcccc@{}}
\toprule
 & $K$ & $c+K$ & $2c+K$ & $3c+K$\\
\midrule
$X_i+Y_0$ & $X_i^{(0)}$ & $X_i^{(1)}$ & $X_i^{(0)}+\kappa$ & $X_i^{(1)}+\kappa$\\
$X_i+Y_{j_*}$ & $X_i^{(1)}+\kappa_*+4c$ & $X_i^{(0)}$ & $X_i^{(1)}$ & $X_i^{(0)}+\kappa_*$\\
\bottomrule
\end{tabular}
\caption{Parts of the two sums in each coset, translated back to $K$.}
\label{tab:sumsets}
\end{table}

The columns for $c+K$ and $2c+K$ give $X_i^{(1)}=X_i^{(0)}$ and $X_i^{(0)}+\kappa=X_i^{(0)}$. The column for $3c+K$ then gives $X_i^{(0)}+\kappa_*=X_i^{(0)}$, and the column for $K$ gives $X_i^{(0)}+4c=X_i^{(0)}$. Consequently $2\delta=4c+2\kappa$ preserves every $X_i$. By Proposition~\ref{prop:types}, the nonzero period $(2\delta,0)$ of $A$ contradicts Lemma~\ref{thm:aperiodic}.
\end{proof}

\subsection{Pairs over an odd cyclic group}\label{sec:pairs}
When $|P|=16$ in Proposition~\ref{prop:one}, each pair $Y_j$ lies in $P$. For $G=P\times M\times C_q$ with $M$ cyclic of odd order, the two points of $Y_j$ can lie in different layers $P\times\{t\}$ of $P\times M$. Even their projection to $P$ need not be a subgroup coset when $P=C_4\times C_2$, since its difference can have order four. In Lemma~\ref{lem:pairs} we show that each layer of the projection $U$ comes from a single slice $X_i$. This defines a map from $M$ to $C_q$. Lemma~\ref{lem:fiber-kernel} identifies a character whose kernel preserves every fiber of that map.

\begin{lemma}\label{lem:fiber-kernel}
Let $M=C_{r^k}$ with $k\ge1$, or $M=C_{rs}$. For a nonconstant function $\varphi:M\to C_q$ set $F_i=\varphi^{-1}(i)$ for $i\in C_q$. There is a nontrivial character $\chi$ of $M$ such that $\widehat{F_i}(\chi)\ne0$ for some $i$, and $\varphi$ is constant on each coset of $N=\ker\chi$. If $M=C_{r^k}$, we can take a character of largest order $r^{k_*}$ in $\cup_i\operatorname{supp}\widehat{F_i}$ such that $N=r^{k_*}M$.
\end{lemma}

\begin{proof}
Write $\mathcal S=\bigcup_i\supp\widehat{F_i}$. By Fourier inversion~\eqref{eq:inv}, $\mathcal S$ contains a nontrivial character, since some $\ind_{F_i}$ is nonconstant. Since Fourier inversion makes each $\ind_{F_i}$ constant on every coset of $\ker\chi$, it suffices to choose $\chi\in\mathcal S$ such that every character in $\mathcal S$ is trivial on $\ker\chi$.

For $M=C_{r^k}$ choose $\chi\in\mathcal S$ of largest order $r^{k_*}$. Since $M$ is cyclic, $\ker\chi=r^{k_*} M$. Every character in $\mathcal S$ has order dividing $r^{k_*}$, and so is trivial on $r^{k_*} M$.

Now let $M=C_{rs}\simeq C_r\times C_s$. A faithful character in $\mathcal S$ suffices. If none occurs, every character in $\mathcal S$ is trivial on at least one component. Grouping the terms of \eqref{eq:inv} by component, with the constant term in the first sum,
we get
\[
 \ind_{F_i}(u,v)=g_i(u)+h_i(v).
\]
If $g_i(u_1)\ne g_i(u_2)$, then $\ind_{F_i}(u_1,v)-\ind_{F_i}(u_2,v)$ is a fixed nonzero number for every $v$. The difference must be $1$ or $-1$, so $h_i$ is constant. Thus each nonempty fiber depends on just one coordinate. Two nonempty fibers depending on different coordinates would intersect. Thus the elements in each fiber is determined by the same coordinate.
Any nontrivial $\chi\in\mathcal S$ has the other component as kernel, as required.
\end{proof}

%

\begin{lemma}\label{lem:pairs}
Let $M=C_{r^k}$ with $k\ge1$, or $M=C_{rs}$.
Let $P=C_2^d$ with $d\ge1$. When $M=C_r$, we also allow
$P=C_4\times C_2$. No factorization of $P\times M\times C_q$
with a factor of size $2q$ has full rank.
\end{lemma}

\begin{proof}
Suppose $G=P\times M\times C_q=A\oplus B$ is a normalized full-rank
factorization with $|B|=2q$. Put $H=P\times M$.
Since $q\nmid|H||A|$, Lemma~\ref{lem:slice} gives
$U=\bigsqcup_{i\in C_q}X_i$ and $H=U\oplus Y_j$, where
$X_i$ and $Y_j$ are the slices of $A$ and $B$ along $C_q$.
For each $i$ the sum $X_i+Y_j$ is independent of $j$.
Each $Y_j$ has two points. Write
\[
 Y_j=\{(x_j,v_j),(y_j,w_j)\},\qquad (x_0,v_0)=(0,0),
 \qquad \delta_j=y_j-x_j,\quad \epsilon_j=w_j-v_j.
\]
We have $\gcd(|M|,|B|)=1$. By \cite[Theorem~3.18]{SS} we may replace $B$ by its image
\[
B'=\bigcup_{j\in C_q} \tilde{Y}_j\times\{0\}\times\{j\},\qquad \tilde{Y}_j=\{x_j,y_j\}.
\]
The projection is injective on $B$, so $x_j\ne y_j$ for every $j$, and $\bigcup_j \tilde{Y}_j$ still generates $P$. For $t\in M$ let $U_t=\{x\in P:(x,t)\in U\}$ and $X_{i,t}=\{x\in P:(x,t)\in X_i\}$. In $A\oplus B'$ the whole $M$-coordinate comes from $A$. Applying Lemma~\ref{lem:slice} along $C_q$ and restricting to $t$
gives $P=U_t\oplus \tilde{Y}_j$, $|U_t|=|P|/2$ and $X_{i,t}+\tilde{Y}_j$ is independent of $j$.

The original factorization $H=U\oplus Y_j$ gives a further relation between layers. By \eqref{eq:flip},
$(2\delta_j,2\epsilon_j)\in\per(U)$. Separating the coprime components and using $\langle2\epsilon_j\rangle=\langle \epsilon_j\rangle$ in the odd-order group $M$ gives $(2\delta_j,0),(0,\epsilon_j)\in\per(U)$. Thus
\begin{equation}\label{eq:Mper}
 U_{t-\epsilon_j}=U_t,\qquad U_t+2\delta_j=U_t.
\end{equation}

If $P$ is elementary abelian, the $\delta_j$ are subgroup cosets whose union generates $P$ and contains zero. By Lemma~\ref{lem:cosets} the common sum $X_{i,t}+\delta_j$ equals $P$ whenever $X_{i,t}\ne\varnothing$. Directness gives $2|X_{i,t}|=|P|$. Since $X_{i,t}\subseteq U_t$, we have $X_{i,t}=U_t$. The disjointness of the $X_i$ gives the uniqueness of $i$ for this $t$.

Consider $P=C_4\times C_2$ and $M=C_r$. If some $\epsilon_j\ne0$, all $U_t$ coincide by~\eqref{eq:Mper}. This common four-point set generates $P$. A difference $\delta_j$ of order four would give it a two-point image in $P/\langle2\delta_j\rangle\simeq C_2^2$, this is impossible.
Every $\delta_j$ consequently has order two. The sets $\delta_j=x_j+\langle \delta_j\rangle$ are  cosets as required in
Lemma~\ref{lem:cosets}, and their union generates $P$.
For nonempty $X_{i,t}$ this gives $X_{i,t}+\delta_j=P$, hence
$|X_{i,t}|=4=|U_t|$.

It remains to consider $v_j=w_j=u_j$ for every $j$. Here $u_0=0$ and some $u_j\ne0$ by generation. The common sums at $t$ give $X_{i,t-u_j}+\tilde{Y}_j=X_{i,t}+\tilde{Y}_0$. Both sums are direct. Since the $v_j$ generate $M$, the size of $X_{i,t}$ is independent of $t$ for each $i$.
No $X_{i,t}$ is a singleton, otherwise  $\widetilde Y_j=\widetilde Y_0$ for all $j$, and $\widetilde Y_0$ alone cannot generate $P$. If a layer splits between two or more slices, then its four points  split into two pairs. The same two indices then give pairs in every layer.

Write $\widetilde Y_0=\{0,\delta_0\}$ and translate any such pair $X_{i,t}$ to $\{0,\delta_X\}$. Then
\[
 \{0,\delta_X\}+\widetilde Y_j=\{0,\delta_X,\delta_0,\delta_0+\delta_X\}
 \quad\text{for all }j.
\]
It follows that $\langle \delta_X,\delta_0\rangle=P$, since the union of the
$\widetilde Y_j$ generates $P$. If $\delta_X$ has order four, then $\delta_0\notin\langle \delta_X\rangle$. Of the four points on the right, only $0$ and $\delta_0$ remain in the set after addition of $\delta_X$. Thus every $\widetilde Y_j$ equals $\widetilde Y_0$, a contradiction.
So $\delta_X$ has order two and $\delta_0$ has order four.
Fix $z\in\bigl(\bigcup_j \widetilde Y_j\bigr)\setminus \widetilde Y_0$. For every pair $X_{i,t}$ the point $z$ is either $\delta_X$ or $\delta_0+\delta_X$.
These two possibilities have orders two and four, respectively. Consequently $\delta_X=z$ if $2z=0$ and $\delta_X=z-\delta_0$ otherwise, independently of $i,t$. Then $(\delta_X,0,0)$ is a nonzero period of $A$. The group $(C_4\times C_2)\times C_{qr}$ satisfies \eqref{eq:hyp}
by Proposition~\ref{prop:types}, so Lemma~\ref{thm:aperiodic} rules out the split. This proves the claim.

Define $\varphi:M\to C_q$ by $X_{\varphi(t),t}=U_{(t)}$ and put $F_i=\varphi^{-1}(i)$. The projection of $A$ generates $C_q$ and contains zero, so $\varphi$ is nonconstant.
The number of points of $X_i+Y_j$ in layer $t$ equals
\[
 |X_{i,t-v_j}|+|X_{i,t-w_j}|=\frac{|P|}{2}(\ind_{F_i}(t-v_j)+\ind_{F_i}(t-w_j)).
\]
Even when $v_j=w_j$, the two contributions are disjoint, by
$H=U\oplus Y_j$. The left side is independent of $j$.
Dividing out $|P|/2$ and taking the Fourier transform on $M$ gives
\begin{equation}\label{eq:odd-pair}
 \widehat{F_i}(\chi)\bigl(\chi(v_j)+\chi(w_j)\bigr)
   =\widehat{F_i}(\chi)\bigl(1+\chi(w_0)\bigr).
\end{equation}
If $\widehat{F_i}(\chi)\ne0$ for some $i$, then
$\chi(v_j)+\chi(w_j)$ is independent of $j$. The sum is nonzero because $M$ has odd order. Two unit complex numbers with a given nonzero sum are determined up to order, since their midpoint determines the chord of the unit circle, including a repeated endpoint. Keeping $Y_0$ fixed and reordering the other pairs if necessary, we get $v_j\in N$ and  $w_j\in w_0+N$. Since $B$ generates $M$ under projection, $w_0+N$ generates $M/N$.

The function $\varphi$ is constant on cosets of $N$ but nonconstant on $M$. Thus some $t_0$ satisfies $\varphi(t_0)\ne\varphi(t_0-w_0)$. For $t\in t_0+N$ we have
\[
 \varphi(t-v_j)=\varphi(t),\qquad
 \varphi(t-w_j)=\varphi(t-w_0)\ne\varphi(t).
\]
Only $(x_j,v_j)$ contributes to $X_{\varphi(t)}+Y_j$ in layer $t$.
Comparison with $Y_0$ gives $U_{(t-v_j)}+x_j=U_{(t)}$ on $t_0+N$. By \eqref{eq:Mper}, $U_{(t-w_0)}=U_{(t)}$ for every $t$, since $\epsilon_0=w_0$. Every coset of $N$ is a translate of $t_0+N$ by a multiple of $w_0$. Hence $U_{(t-v_j)}+x_j=U_{(t)}$ on all of $M$.

It follows that $(x_j,v_j)\in\per(U)$ for each $j$.
Coprimality gives $(x_j,0),(0,v_j)\in\per(U)$, and
\eqref{eq:Mper} gives $(0,w_j)\in\per(U)$ as well.
Since the $v_j,w_j$ generate $M$, all $U_{(t)}$ equal a single set $U_*$. Since $(x_j,0)$ preserves $U$, \[
 U_*+x_j=U_*,\qquad U_*+y_j=P\setminus U_* .
\]
Modulo $K=\per(U_*)$, all $x_j$ are zero and all $y_j$ have the same nonzero image. This image has order two by \eqref{eq:flip} and generates $P/K$, since $\bigcup_j \widetilde Y_j$ generates $P$. Thus $[P:K]=2$. The $K$-periodic set $U_*$ has exactly $|K|$ points and is a single coset of $K$. But $U_*$ is the projection
of $A$ onto $P$, a contradiction. This completes the proof.
\end{proof}

\begin{proposition}\label{prop:several}
Suppose that $G$ be an abelian group in $\{(C_4\times C_2)\times C_{qr},C_2^3\times C_{qr},C_2^2\times C_{qrs}\}$. Then $G$ has the \ReD\ property.
\end{proposition}

\begin{proof}
Suppose that one of these groups $G$ admits a full-rank factorization.
Since $\Omega(|G|)=5$, at least one factor size has at most two prime
factors counted with multiplicity.
After relabeling the odd primes, the possible sizes are
$1,2,4,q,qr,2q$. The first two cannot give affine generation
of a noncyclic group. Proposition~\ref{prop:types} gives
\eqref{eq:hyp}, so Corollary~\ref{cor:sizes} excludes $q$ and $qr$.

For sizes $4$ and $2q$, write $G=H\times C_q$ with $H=P\times M$
as in Table~(\ref{tab:auxiliary-groups}).
\begin{table}[htbp]
\centering
\begin{tabular}{@{}lll@{}}
\toprule
$G$ & $P$ & $M$\\
\midrule
$(C_4\times C_2)\times C_{qr}$ & $C_4\times C_2$ & $C_r$\\
$C_2^3\times C_{qr}$ & $C_2^3$ & $C_r$\\
$C_2^2\times C_{qrs}$ & $C_2^2$ & $C_{rs}$\\
\bottomrule
\end{tabular}
\caption{The decomposition $G=P\times M\times C_q$ in
Proposition~\ref{prop:several}.}
\label{tab:auxiliary-groups}
\end{table}
In each row $H$ is a maximal subgroup and hence a \Ha\ group. Thus $H$ has the \ReD\ property and $q\nmid|H|$.
Proposition~\ref{prop:four} excludes size $4$.
The pairs $(P,M)$ in the table satisfy the hypotheses of
Lemma~\ref{lem:pairs}, which excludes size $2q$.
\end{proof}

\section{Higher powers in a cyclic odd component}\label{sec:powers}
Throughout this section $q,r$ are distinct odd primes. In proving each proposition we assume that $G=H\times C_{q^k}$ admits a normalized full rank factorization. The groups in these propositions satisfy \eqref{eq:hyp} by Proposition~\ref{prop:types}. Hence both factors are aperiodic by Lemma~\ref{thm:aperiodic}, and every nontrivial proper quotient of $G$
is a \Ha\ group.

Write $G=A\oplus B$, with level $k$ belonging to $B$, and set $n=q^{k-1}$. By \eqref{eq:digits},
\[
 m_i=\sum_{h\in C_q}|A_{i,h}|,\qquad b_j=|B_{j,\ell}|,\qquad
 \sum_{i\in C_n} m_i=|A|,\qquad \sum_{j\in C_n} b_j=|B|/q.
\]
The number $b_j$ is independent of $\ell$. Each factor meets at least two residue classes modulo $q$. Otherwise, its projection to $C_{q^k}$ lies in a coset of $qC_{q^k}$. The digits $\lambda_j$ in Lemma~\ref{lem:top} are chosen independently for $j$ modulo $n$. For $k=3$, for instance, each class modulo $q$ contains $q$ such indices.

Two restrictions on these counts will be useful. Lemma~\ref{lem:single} rules out $m_i=1$, since it gives $B$ the period $(0,n)$. Whenever Lemma~\ref{lem:top} applies, we also have \begin{equation}\label{eq:large-slice}
 \max_{j\in C_n} b_j\ge2.
\end{equation}
Indeed, if every nonempty $B_{j,\ell}$ is a singleton, changing its point at a fixed $j$ gives a nonzero period of $A$ by part (\ref{it:top3}) of Lemma~\ref{lem:top}. If no point changes, then $(0,n)$ is a period of $B$.

\subsection{An elementary component of order four}

\begin{proposition}\label{prop:fourth}
The group $C_2^2\times C_{q^4}$ has the \ReD\ property.
\end{proposition}
\begin{proof}
Let $P=C_2^2$. Suppose that $P\times C_{q^4}=A\oplus B$ has full rank and assign the fourth level to $B$. By~\eqref{eq:counts}, for $z\in C_{q^3}$
\[
 \sum_{i\in C_{q^3}} m_i b_{z-i}=4.
\]
Choose $j$ with $b_j>0$. Taking $z=i+j$ shows every $m_i\le4$. No $m_i$ equals one by Lemmas~\ref{thm:aperiodic} and ~\ref{lem:single}.
If $m_i=3$, then $b_j=1$ and the remaining terms in that equation sum to one, which forces another $m_{i'}=1$. This contradicts Lemma~\ref{lem:single}.  Hence
$m_i\in\{0,2,4\}$ for every $i$. Since $\exp P=2$ and $4<2q$, the second hypothesis of Lemma~\ref{lem:top} holds for every odd $q$, including $q=3$. Thus
\[
 P\times C_{q^3}=A^-\oplus B^\lambda
\]
for every choice of digits.

The first factor $A^-$ generates the quotient, since it is the image of $A$. The second affinely generates the cyclic component because its occupied residues modulo $q$ are unchanged. Two of these residues differ by a number coprime to $q$, hence by a generator of $C_{q^3}$. If the projection of $B^\lambda$ onto $P$ also affinely generated $P$, then the two coprime component orders would make $B^\lambda$ affinely generate $P\times C_{q^3}$. This gives a full rank factorization of a \Ha\ group. Thus the projection lies in a proper affine subspace of $\F_2^2$ and has at most two points. Since any $B_{j,l}$ occurs in some choice, this also bounds each $b_j$ by two.

Suppose $B_{j,\ell}\ne B_{j,\ell'}$ for some $j$. If $b_j=1$, the
two slices differ by one replacement. If $b_j=2$, choose an
occupied residue $j'\ne j$ and fix a point $z$ in one of its slices. Make two choices which agree at $j'$ and everywhere else except at $j$, where they use $l$ and $l'$. The two projections contain $B_{j,\ell}\cup\{z\}$ and $B_{j,\ell'}\cup\{z\}$, respectively.
The bound of two forces $z$ to belong to both pairs. Thus also in this case we have $B_{j,\ell}\setminus B_{j,\ell'}=\{x\}$ and $B_{j,\ell'}\setminus B_{j,\ell}=\{y\}$. By part (\ref{it:top3}), we obtain the nonzero period $(x-y,0)$ of $A$. If no slice varies, $(0,q^3)$ is a period of $B$. Both alternatives contradict Lemma~\ref{thm:aperiodic}. Thus  $C_2^2\times C_{q^4}$ has the \ReD\ property.
\end{proof}

\subsection{A cyclic components of prime-square order}
Suppose $k=2$, $H=P$ is a $2$-group, and both factor sizes are
divisible by $q$. Write $|A|=aq$ and $|B|=bq$, so $ab=|P|$.
By Lemma~\ref{lem:levels}, level one belongs to $A$ and level two
to $B$. Thus $m_i=a$ for all $i\in C_q$ and $\sum_j b_j=b$.

When Lemma~\ref{lem:top} applies, it gives
$P\times C_q=A^-\oplus B^\lambda$ with $|B^\lambda|=b$.
Since $q\nmid b$, we can use part (\ref{it:slice2}) of Lemma~\ref{lem:slice} with $B^\lambda$ as the first factor. Choosing $\lambda_j=\ell$ shows that $U_i\oplus B_{j,\ell}$ is independent of $i$ for fixed
$j,\ell$. To see that the sum is also independent of $\ell$, we use parts (\ref{it:top1})--(\ref{it:top2}) of Lemma~\ref{lem:top} to write
\[
 \ind_{U_i\oplus B_{j,\ell}}
 =\ind_{U_i}*\ind_{B_{j,\ell}}
 =\sum_{h\in C_q}\ind_{A_{i,h}}*\ind_{B_{j,\ell}}.
\]
Each term in the equation on the right is independent of $\ell$. At cyclic coordinate zero, the sums $U_{-j}\oplus B_{j,\lambda_j}$ partition $P$. Consequently
\begin{equation}\label{eq:regions}
 P=\bigsqcup_{j:b_j>0} R_j,\qquad
 R_j=U_i\oplus B_{j,\ell}.
\end{equation}
for $i,\ell\in C_q$.
\begin{lemma}\label{lem:regions}
Suppose $P$ is a \Ha\ group and the partition ~\eqref{eq:regions} has exactly two nonempty parts. If all nonempty $B_{j,\ell}$ are subgroup cosets, then at least one of $\bigcup_i U_i$ and $\bigcup_{j,\ell}B_{j,\ell}$ fails to affinely generate $P$.
\end{lemma}
\begin{proof}
Let $j_1,j_2$ be the two occupied residues. Since $R_{j_2}$ is the complement of $R_{j_1}$ in $P$, a translation preserves one if and only if it preserves the other. Write $K=\per(R_{j_1})=\per(R_{j_2})$. Since both parts are nonempty, $K<P$.

Write $B_{j,\ell}=c_{j,\ell}+K_{j,\ell}$ for $j=j_1,j_2$.
Then $K_{j,\ell}\le\per(R_j)=K$. Adding $K$ to both sides of~\eqref{eq:regions} gives
\[
 R_j=U_i+c_{j,\ell}+K,
\]
for every $i,\ell$. Fixing $i$ and comparing $\ell$ with $\ell'$ shows that $c_{j,\ell}-c_{j,\ell'}\in K$. Thus $B_{j,\ell}$ maps to a point $\bar c_j$ in $P/R$, independent of $\ell$. Fixing $j,\ell$ and comparing the different $i$ shows that all $U_i$ have the same image $\bar U$. The two parts are disjoint unions of $K$-cosets, so their images remain disjoint and give \[
 P/K=(\bar U+\bar c_{j_1})\sqcup(\bar U+\bar c_{j_2})
     =\bar U\oplus\{\bar c_{j_1},\bar c_{j_2}\}.
\]
The two factors are exactly the images of the two unions in the statement. If those unions affinely generated $P$, the displayed factorization would have full rank in the nontrivial \Ha\ group $P/K$, a contradiction.
\end{proof}

\begin{proposition}\label{prop:square}
For $P=C_2^4$ or $C_4\times C_2$, the group $P\times C_{q^2}$
has the \ReD\ property.
\end{proposition}
\begin{proof}
Suppose the factorization has full rank. If one size is coprime to $q$, take this factor first in Lemma~\ref{lem:slice} with $H=P$ and $k=2$. Its projection
onto $P$ is a generating set containing zero, of size dividing $|P|$. For $C_2^4$ the projection needs four independent vectors besides zero. The least power of two at least five is eight, so the complements have one or two points. Every pair in $C_2^4$ is a coset.

For $C_4\times C_2$ the projection needs two generators besides zero. Its size is four or eight. Only size four allows a complementary pair with difference $\delta$ of order four. In this case $\langle 2\delta\rangle=2P$ and~\eqref{eq:flip} makes the projected
set a union of two $2P$-cosets. Its image in $P/2P\simeq C_2^2$ could not generate that quotient affinely. The surviving pairs have differences of order two and hence are cosets. Thus both groups satisfy the coset hypothesis of part (\ref{it:slice3}) of Lemma~\ref{lem:slice}, a contradiction.

Now $|A|=aq$ and $|B|=bq$, where $ab=|P|$ and $B$ carries level two. Corollary~\ref{cor:sizes} excludes $a=1$ and $b=1$. The ordered possibilities are
\[
 \begin{array}{c|c}
 P & (a,b)\\ \hline
 C_2^4 & (8,2),\ (4,4),\ (2,8)\\
 C_4\times C_2 & (4,2),\ (2,4)
 \end{array}
\]
Interchanging $a$ and $b$ would change which size belongs to the factor having level two. We treat the ordered pairs separately.

\smallskip
\textit{Case~1.} $(8,2)$. In this case, $P=C_2^4$. Since $m_i=8\geq 2q$ when $q=3$, we use Lemma~\ref{lem:variation}.
There are exactly two occupied low residues of $B$, with one point at each digit. Let $W$ be the subgroup in Lemma~\ref{lem:variation}. For each occupied residue all its points have the same image in $P/W$. Thus at most two points affinely generate the elementary abelian group $P/W$, giving $|P/W|\le2$ and $|W|\ge8$.
 By Lemma~\ref{lem:variation}, $\ind_{A_{i,h}}-\ind_{A_{i,h'}}$ is $W$-invariant for all $i,h,h'$. For each $i$ the $q$ slices have total size eight, so they cannot all coincide. A nonzero difference takes the value $1$ or $-1$ on an entire $W$-coset. Thus one slice contains at least eight points. It must be one $W$-coset, with the remaining slices empty. This makes $W$ a period subgroup of $A$, a contradiction.

\smallskip
\textit{Case~2.} $a\leq4$. In this case, from now on $m_i=a$ is even and at most four. For both groups
$\exp P$ divides four, and $4<2q$, so Lemma~\ref{lem:top} gives \eqref{eq:regions} with  at least two nonempty parts.
For $(4,2)$,  the two positive $b_j$ must both equal one. If the unique point in a slice changes as $\ell$ varies, the old and new points give a nonzero period of $A$ by part (\ref{it:top3}) of  Lemma~\ref{lem:top}.
Otherwise all slices are fixed and $(0,q)$ is a period of $B$.

For $(2,8)$ it is $U_i$ that has size two. We are in $C_2^4$,
so each $U_i$ is a coset of an order-two subgroup. Fix $B_{j,\ell}$
nonempty. In Lemma~\ref{lem:cosets} take $X=B_{j,\ell}$ and take
the $U_i$ as the family of cosets. Their union generates $P$ and
their sums with $X$ are all $R_j$. Hence $R_j=P$, contradicting the existence of a second part.

It remains to consider $(4,4)$ and $(2,4)$. A singleton $B_{j,\ell}$ makes all $U_i$ equal in~\eqref{eq:regions}. Their common set of size $a$ cannot
affinely generate $P$. Four points have affine dimension at
most three in $\F_2^4$, and the differences of two points generate only a cyclic subgroup in $C_4\times C_2$. Since $\sum_j b_j=4$ and at least two $b_j$ are positive, exactly two equal two. For $(4,4)$ every pair in $C_2^4$ is a subgroup coset. If all the resulting pairs $B_{j,\ell}$ are subgroup cosets, Lemma~\ref{lem:regions} contradicts full rank. This rules out $(4,4)$, since every pair in $C_2^4$ is a coset.

For $(2,4)$ we are in $P=C_4\times C_2$. If every $B_{j,\ell}$
is a coset, Lemma~\ref{lem:regions}  gives a contradiction. Fix one with a difference $e$ of order four.
If all $U_i$ are cosets, we could hold this $B_{j,\ell}$ fixed
in~\eqref{eq:regions} and deduce $R_j=P$ by Lemma~\ref{lem:cosets}. Thus some $U_i$ has a difference $\delta$ of order four. Directness gives $\delta\ne\pm e$. Put $t=2\delta=2e$, the unique nonzero element of $2P$. Up to translation the corresponding part is $R_j=\{0,\delta,e,\delta+e\}$. This set is aperiodic. Indeed, of the three involutions $t,e-\delta,\delta+e$ only $\delta+e$ belongs to $R_j$, and it sends
$\delta$ to $t+e\notin S$. Any nonzero period subgroup in a $2$-group contains an involution, so $R_j$ is aperiodic.

The other part, being complementary, is also aperiodic. A pair of difference $w$ of order two gives the period $w$
to every sum in ~\eqref{eq:regions} in which that pair occurs. Hence every pair in ~\eqref{eq:regions} has difference of order four. Fix the pair with difference $e$. The only elements of order four in $P$ are $\pm e,\pm \delta$. Directness forces all $U_i$ to be translates of $\{0,\delta\}$. Since their sums with the fixed pair coincide and have no nonzero period, the translates coincide. This contradicts generation by $P$.
\end{proof}

\subsection{A cyclic component of prime-cube order}

\begin{proposition}\label{prop:cube}
The group $C_2^3\times C_{q^3}$ has the \ReD\ property.
\end{proposition}

\begin{proof}
Write $P=C_2^3$ and suppose that $P\times C_{q^3}=A\oplus B$ has full rank. We can project a factor of size coprime to $q$ onto a subset of $P$ of size four or eight, which is a injective. Each complementary slice is a pair or a singleton. Hence is a subgroup coset, which contradicts part (\ref{it:slice3}) of Lemma~\ref{lem:slice}.

Write $|A|=a q^{d_A}$ and $|B|=b q^{3-d_A}$, with $d_A\in\{1,2\}$ and $ab=8$. Corollary~\ref{cor:sizes} leaves $(a,b)=(2,4)$ or $(4,2)$. Level three belongs to $B$. By Lemma~\ref{lem:levels}, $A$ has either both lower levels or just one of them.

\begin{table}[htbp]
\centering
\renewcommand{\arraystretch}{1.4}
\begin{tabular}{@{}ccll@{}}
\toprule
Levels of $A$ & Levels of $B$ & Counts for $A$ & Counts for $B$\\
\midrule
$1,2$ & $3$ & $m_i=a$ & $\sum_j b_j=b$\\
$2$ & $1,3$ & $m_i=a_\sigma$, $\sum_\sigma a_\sigma=a$
 & $\sum_{j\equiv\sigma} b_j=b$\\
$1$ & $2,3$ & $\sum_{i\equiv\sigma}m_i=a$
 & $b_j=b^{*}_\sigma$, $\sum_\sigma b^{*}_\sigma=b$\\
\bottomrule
\end{tabular}
\caption{Slice counts for $P\times C_{q^3}$. All congruences in the table are modulo $q$. The entries involving $\sigma\in C_q$ apply to $i,j\in C_{q^2}$ congruent to $\sigma$.}
\label{tab:levels}
\end{table}

Table~\ref{tab:levels} records the counts in the three cases. Level one distributes the points equally among the classes modulo $q$. Level two distributes the points of each such class equally among its $q$ residues modulo $q^2$. For $B$ the number of points at residue $j$ modulo $q^2$ is $qb_j$ by level three. For example, in the second row $B$ has $bq$ points in each class $\sigma$, so $\sum_{j\equiv\sigma\pmod q} qb_j=bq$.

\smallskip
\textit{Case~1.} Both levels one and two belong to $A$. In this case, We have $m_i=a\in\{2,4\}$ for every $i$. These counts are even and less than $2q$, so Lemma~\ref{lem:top} applies. The sum $\sum_j b_j=b$ has at least two positive terms. By \eqref{eq:large-slice}, $b=4$, so $a=2$. Each $U_i$ is a pair.

Fix $\lambda$. Since $|B^\lambda|=4$, we can apply
Lemma~\ref{lem:slice} to $P\times C_{q^2}=B^\lambda\oplus A^-$ with $B^\lambda$ first. For $\sigma\in C_q$, put
$ Y_\sigma^\lambda=
 \cup_{j\equiv\sigma\pmod q}B_{j,\lambda_j}$.
For each occupied $\sigma$, the sum $Y_\sigma^\lambda+U_i$ is independent of $i$ by  part (\ref{it:slice2}) of Lemma~\ref{lem:slice}.
The pairs $U_i$ are subgroup cosets whose union affinely generates $P$, so Lemma~\ref{lem:cosets} gives $Y_\sigma^\lambda+U_i=P$. At least two classes $\sigma$ are occupied, yet for fixed $i$ the corresponding sums are disjoint by part (\ref{it:slice1}) of Lemma~\ref{lem:slice}. This is impossible.

\smallskip
\textit{Case~2.} Only level two belongs to $A$.
For $i\equiv\sigma\pmod q$, the second row of Table~\ref{tab:levels} gives $m_i=a_\sigma$ and $\sum_\sigma a_\sigma=a$. At least two $a_\sigma$ are positive since $A$ generates the cyclic component.
If $a_\sigma=1$, every $i\equiv\sigma\pmod q$ has $m_i=1$, so $(0,q^2)$ is a period of $B$ by  Lemma~\ref{lem:single},
contrary to Lemma~\ref{thm:aperiodic}. Hence $a=4$, $b=2$, and the two positive $a_\sigma$ are both two. Since $m_i\le2<q$, we can use Lemma~\ref{lem:top}. The two points at any occupied $i$ must have the same highest digit, since a singleton $A_{i,h}$ gives $B$ a period by part (\ref{it:top3}) of Lemma~\ref{lem:top}. Thus every nonempty $U_i$ is a single slice $A_{i,h}$. A pure $P$-period of $A^-$ preserves each such slice and lift to $A$ by Remark~\ref{rem:lift}. Since $A$ is aperiodic, $A^-$ cannot have nonzero pure $P$-periods.

Levels one and three of $B$ give
\begin{equation}\label{eq:cubecount}
 \sum_{j\equiv\sigma\pmod q} b_j=2\qquad(\sigma\in C_q).
\end{equation}
In $P\times C_{q^2}$ any period with nonzero cyclic coordinate yields the pure period $(0,q)$, since the component orders are coprime and every nonzero subgroup of $C_{q^2}$ contains $q$.

Suppose first that $A^-$ is aperiodic. Every $B^\lambda$ must be periodic because $P\times C_{q^2}$ is a \Ha\ group. A period $(0,q)$ makes all $q$ summands in \eqref{eq:cubecount} equal, which is impossible since $q\nmid2$. Hence each $B^\lambda$ has
a nonzero pure $P$-period. Its nonempty slices have even size, so each class $\sigma$ contains exactly one occupied residue $j$, with $b_j=2$. The selected pairs all have the same direction for a fixed $\lambda$. Changing one digit leaves a pair in another class unchanged. Its unique nonzero period determines the direction for both choices. By Remark~\ref{rem:lift}, one nonzero vector preserves every $B_{j,\ell}$, which contradicts the aperiodicity of $B$.

Suppose next that $A^-$ is periodic. As $A^-$ has no nonzero pure $P$-period, $K=\langle(0,q)\rangle\le\per(A^-)$. In each of its
two occupied classes, $A^-$ has the same pair at all $q$ residues. Writing bars for images modulo $K$, we obtain
\[
 P\times C_q=\overline A\oplus\overline B^\lambda,\qquad
 \overline A=A^-/K,\quad |\overline A|=4,\quad
 \overline B^\lambda=B^\lambda/K.
\]
The quotient map is injective on $B^\lambda$. Consequently the slices $Y_\sigma^\lambda=\bigcup_{j\equiv\sigma\pmod q}
B_{j,\lambda_j}$ of $\overline B^\lambda$ have size two by
\eqref{eq:cubecount}. Fix one of the two nonempty slices $X$ of $\overline A$. Since $q\nmid4$, By part(\ref{it:slice2}) of Lemma~\ref{lem:slice}, $X+Y_\sigma^\lambda$ is independent of $\sigma$. If $\lambda,\lambda'$ differ only at $j$, choose $\tau\not\equiv j\pmod q$. Then
\[
 X+Y_\sigma^\lambda=X+Y_\tau^\lambda
 =X+Y_\tau^{\lambda'}=X+Y_\sigma^{\lambda'}.
\]
Thus the sum is independent of both $\sigma$ and $\lambda$. The union of all these pairs is the projection of $B$ to $P$, which affinely generates $P$. Lemma~\ref{lem:cosets} forces the common sum to equal $P$, although $|X|\,|Y_\sigma^\lambda|=4<8$.

\smallskip
\textit{Case~3.} Only level one belongs to $A$. For each $\sigma\in C_q$ we have $\sum_{i\equiv\sigma\pmod q}m_i=a$. Since $B$ is aperiodic, by Lemma~\ref{lem:single}, all $m_i\neq 1$. Since $a$ is two or four, the positive counts in each class are $2$, $4$ or $2+2$. They are even and less than $2q$, so we can use Lemma~\ref{lem:top}. Levels two and three of $B$ give $b_j=b^{*}_\sigma$ for
$j\equiv\sigma\pmod q$, with $\sum_\sigma b^{*}_\sigma=b$. At least two $b^{*}_\sigma$ are positive and one is at least two by \eqref{eq:large-slice}. Thus $b=4$ and $a=2$.

Each class of $A$ now contains a single occupied residue $i$, and both points there have the same highest digit by part (\ref{it:top3}) of Lemma~\ref{lem:top}. Thus a pure $P$-period of $A^-$ lifts to $A$. Translation by $(0,q)$ sends each occupied residue to an empty one, ruling out any period with nonzero cyclic coordinate. Hence $A^-$ is aperiodic and every $B^\lambda$ is periodic.

If every $B^\lambda$ has period $(0,q)$, then $B_{j,\lambda_j}=B_{j+q,\lambda_{j+q}}$ for every $j,\lambda$. Keeping all other indices fixed and changing only $\lambda_j$ shows that each $B_{j,\ell}$ is independent of $\ell$, so $B$ has period $(0,q^2)$. Hence we may fix a choice $\lambda^*$ for which $B^{\lambda^*}$ does not have period $(0,q)$. A nonzero pure $P$-period of $B^{\lambda^*}$ forces every $b^*_\sigma$ to be even since $\sum_\sigma b^*_\sigma=4$ and at least two classes are occupied, precisely two classes are occupied and both have $b^*_\sigma=2$.

In either occupied class, choose distinct residues $j,j'$ modulo $q^2$. Any two prescribed pairs at $j,j'$ occur together in some $B^\lambda$. If their directions differed, no nonzero pure $P$-period preserves both.
Since translation by $q$ cycles through the class, the period $(0,q)$ forces the pairs to coincide. Since both possibilities are impossible, all pairs in the class have the same direction, including pairs at the same residue, which we can compare with a fixed pair at $j'$. The pure $P$-period of $B^{\lambda^*}$ identifies the directions of the two classes. Their common direction gives a nonzero period of $B$, contrary to Lemma~\ref{thm:aperiodic}.
\end{proof}

\subsection{A square and a distinct odd prime}

\begin{proposition}\label{prop:last}
The group $C_2^2\times C_{q^2}\times C_r$ has the \ReD\ property.
\end{proposition}
\begin{proof}
Put $P=C_2^2$,  $H=P\times C_r$, and suppose that
$G=H\times C_{q^2}=A\oplus B$ has full rank. Since $\Omega(|G|)=5$, one factor size belongs to $\{1, 2, 4, q, q^2, r, qr, 2r, 2q\}$. The first two cannot generate $V$ affinely, and the sizes $q,q^2,r,qr$  are excluded by Corollary~\ref{cor:sizes}. For size four the prime
coordinate in Proposition~\ref{prop:four} is $C_r$. Its complementary  group $P\times C_{q^2}$ is a \Ha\ group by \eqref{eq:list} and therefore has the \ReD\ property.

For size $2r$, apply Lemma~\ref{lem:pairs} to $P\times M\times C_r$ with $M=C_{q^2}$.  In Lemmas~\ref{lem:fiber-kernel} and~\ref{lem:pairs}
the roles of $q$ and $r$ are interchanged. The layer map is now $\varphi:M\to C_r$, and the exponent in $M=C_{q^k}$ is $k=2$. Choose a character $\chi$ of largest order in
$\mathcal S=\bigcup_{i\in C_r}\supp\widehat{F_i}$, where
$F_i=\varphi^{-1}(i)$. Since $\varphi$ is nonconstant, we have $(\ord(\chi),N)=(q,qM)$ or $(q^2,\{0\})$, and  $N=\ker\chi$.  Every character in $\mathcal S$ is trivial on $N$, so $F_i$ is a union of $N$-cosets by \eqref{eq:inv}. For size $2q$, Lemma~\ref{lem:pairs} requires a direct factor $C_q$, which the cyclic group $C_{q^2}$ does not have.

It remains to consider $|A|=2q$ and $|B|=2qr$. Let $A^0$ be the projection of $A$ to $P\times C_{q^2}$ and, for $t\in C_r$, set
\[
 B^{(t)}=\{(x,z)\in P\times C_{q^2}:(x,t,z)\in B\}.
\]
Since $r\nmid |A|$, by part (\ref{it:slice1}) of  Lemma~\ref{lem:slice}, we obtain a injective from $C_r$ to  $A$ and
\begin{equation}\label{eq:bt}
 P\times C_{q^2}=A^0\oplus B^{(t)},\qquad
 |A^0|=|B^{(t)}|=2q\quad(t\in C_r).
\end{equation}
The projection preserves the $C_{q^2}$-coordinate, so $A$ and $A^0$ have the same count polynomial. By Lemma~\ref{lem:levels}, one level belongs to $A$ and $A^0$, and the other to $B$ and every $B^{(t)}$. We use $A_{i,h},B_{i,h}\subseteq H$ for the slices at $i+hq$. In particular,
\[
 (x,t)\in B_{i,h}\quad\Longleftrightarrow\quad
 (x,i+hq)\in B^{(t)}.
\]

\smallskip
\noindent\textit{Case 1.} Level two belongs to $A$. The sizes $|A_{i,h}|$ are independent of $h$ and sum over $i$ to two. Since $A$ meets at least two classes modulo $q$, precisely two are occupied and all their slices are singletons. Write $A_{i,h}=\{x_{i,h}\}$ at the two occupied residues.  Since $W=\{0\}$ gives $A$ the period $(0,q)$, the subgroup $W\le H$ generated by all $x_{i,h}-x_{i,h'}$ is nonzero. Every difference $\ind_{B_{i,h}}-\ind_{B_{i,h'}}$ is $W$-invariant.

Fix $i,h$ and a point $u=(x,t)\in B_{i,h}$. By level one in
\eqref{eq:bt}, $B^{(t)}$ has just two points with cyclic coordinate congruent to $i$ modulo $q$. Since $q\ge3$, there is a digit $h'$ with $u\notin B_{i,h'}$. Thus
\[
 \ind_{B_{i,h}}(u+w)-\ind_{B_{i,h'}}(u+w)=1
 \qquad(w\in W).
\]
In particular $u+W\subseteq B_{i,h}$. The choice of $h'$ can depend on $u$, but $W$ is fixed. Hence $W\times\{0\}\le\per(B)$, contrary to Lemma~\ref{thm:aperiodic}.

\smallskip
\noindent\textit{Case 2.} Level one belongs to $A$.  Since $m_i=2<q$ at every residue, so we can use Lemma~\ref{lem:top}. By part (\ref{it:top3}) of Lemma~\ref{lem:top}, if  $A_{i,h}$ is a singleton, then $B$ is periodic. Thus the two points at $i$ must have the same highest digit. For $i\in C_q$ and $t\in C_r$,  put
\[
 b_{i,t}=|\{x\in P:(x,t)\in B_{i,\ell}\}|,\qquad
 Y_{i,t}^\lambda=\{x\in P:(x,t)\in B_{i,\lambda_i}\}.
\]
By level two of $B^{(t)}$, the count $b_{i,t}$ is independent of $\ell$ and $\sum_i b_{i,t}=2$ for each $t$. For every choice of digits we have
\[
 H\times C_q=A^-\oplus B^\lambda,\qquad
 |Y_{i,t}^\lambda|=b_{i,t},\qquad |B^\lambda|=2r.
\]
The digit $\lambda_i$ is shared by all $t$ at a fixed $i$. Only choices at distinct residues $i$ are independent.

We claim that $A^-$ is aperiodic. In fact, since there is only one occupied digit at each $i$,  any pure $H$-period lifts to $A$. A nonzero pure $C_q$-period makes all $U_i$ the same pair. Its projection could not affinely generate $P$. Since $\gcd(|H|, q)=1$, $A^-$ has not  nonzero period.
Since $H\times C_q$ is a \Ha\ group and $A^-$ is aperiodic, every $B^\lambda$ is periodic. The size $2r$ excludes a nonzero pure $C_q$-period, so each choice has a nonzero pure $P$-period or a nonzero pure $C_r$-period.

If some $b_{i,t}=1$, the singleton $Y_{i,t}^\lambda$ rules out a nonzero pure $P$-period for every choice. Then each $B^\lambda$ must be invariant under the entire component $C_r$, since $r$ is prime. For arbitrary $j,\ell$, takeing $\lambda_j=\ell$, we have
\[
 \begin{aligned}
 (x,t)\in B_{j,\ell}&\iff (x,t,j)\in B^\lambda\\
 &\iff (x,t+1,j)\in B^\lambda\\
 &\iff (x,t+1)\in B_{j,\ell}.
 \end{aligned}
\]
Thus $(0,1,0)$ is a period of $B$ in $P\times C_r\times C_{q^2}$.

If all $b_{i,t}\neq 1$, then for each $t$ there is a unique residue $\iota(t)$ with $b_{\iota(t),t}=2$. The map $\iota$ is nonconstant since $B$ meets at least two classes modulo $q$. A nonzero pure $C_r$-period of any $B^\lambda$ makes $\iota$ constant. Hence each choice has a nonzero pure $P$-period $w_\lambda$, the unique nonzero period of every occupied pair $Y_{i,t}^\lambda$.

For choices $\lambda,\lambda'$ differing only at $j$, take $t$ with $\iota(t)\ne j$. The pair at $(\iota(t),t)$ is unchanged, so $w_\lambda=w_{\lambda'}$. Changing one digit at a time gives a common $w\ne0$ for all choices. Taking $\lambda_j=\ell$ in turn for every $j,\ell$ shows that $B_{j,\ell}+(w,0)=B_{j,\ell}$. Thus $(w,0,0)$ is a period of $B$. Both periods contradict Lemma~\ref{thm:aperiodic}. Thus $C_2^2\times C_{q^2}\times C_r$ has the \ReD\ property.
\end{proof}

\section{Proof of Theorem~\ref{thm:scope:intro}}\label{sec:final}

\begin{proof}[Proof of Theorem~\ref{thm:scope:intro}]
The trivial group is covered by convention. If $G$ is a \Ha\ group, apply \cite[Lemma~1]{Groups}. We may therefore assume that $G$ is nontrivial, satisfies \eqref{eq:hyp} and is not a \Ha\ group. The hypothesis on maximal subgroups gives \eqref{eq:hyp}. Hence any subgroup of $G$ that fails the \Ha\ $2$-property must be $G$ itself.

\smallskip
\textit{Case~1.} Cyclic groups. In this case, write $G=C_n$.
If $n$ has at least five distinct prime divisors,  choose any five of them. With four prime divisors, one must occur at least twice. With three primes, either one occurs at least three times or two occur at least twice. with two primes, the smaller exponent  must be at least two and the larger at least three. Every cyclic group of prime power order is already a Haj\'os group. Thus $n$ has a divisor of one of $\{pqrst, p^2qrs, p^3qr, p^2q^2r, p^3q^2\}$.

Let $m_0$ be a divisor of $n$ of one of $\{pqrst, p^2qrs, p^3qr, p^2q^2r, p^3q^2\}$. Since $m_0$ divides no cyclic order in \eqref{eq:list}, the subgroup of order $m_0$ fails the \Ha\ $2$-property. Hence $m=m_0$ and $\Omega(m)=5$. In a factorization of $G$, one size has at most two prime factors counted with multiplicity. A singleton cannot affinely generate $G$, and Corollary~\ref{cor:sizes} excludes all
other such sizes because every component is cyclic. This also follows from the cyclic criterion \cite[Corollary~5.1]{SS}.

\smallskip
\textit{Case~2.} Noncyclic primary groups. For $p\ge5$, the partition of $G$ contains $(2,1)$ or $(1,1,1)$ since $(1,1)$ occurs in Sands's list~\eqref{eq:list}. Neither larger type is \Ha, so $G$ is $C_{p^2}\times C_p$ or $C_p^3$. These are covered by \cite[Corollary~1]{Groups} and \cite[Theorem~1.2]{DLZ2026}, respectively.

For $p=3$, every nontrivial abelian group of order dividing $27$ is a \Ha\ group, and no noncyclic group of order $81$ is. Thus $|G|\ge81$. Starting with a subgroup isomorphic to $C_3^2$, take two successive extensions of index three inside $G$. At each step the quotient by the current subgroup has a subgroup of order three. The resulting noncyclic subgroup of order $81$ must equal $G$. The result follows from \cite[Theorem~13]{HOS}.

For $p=2$, first suppose that the partition contains $(3,2)$ or $(2,2,1)$. Both give non-\Ha\ subgroups of order $32$, so $G$ is $C_8\times C_4$ or $C_4^2\times C_2$. The first embeds in $C_8^2$, which has the \ReD\ property by \cite[Theorem~16]{HOS}. Its subgroup $C_8\times C_4$ inherits the property \cite[Theorem~4]{HOS}.
The second has the property by \cite[Corollary~2]{Groups}.

If neither partition embeds, the only possibility with two parts of size at least two is $(2,2)$. Otherwise $G$ is elementary abelian or has partition $(a,1,\ldots,1)$ with $a\ge2$. The case of just two parts is in Sand's list~\eqref{eq:list}. With at least
three parts and order at least $64$, the group contains a
subgroup with one of the following partitions of six.
\[ (4,1,1),\qquad (3,1,1,1),\qquad
 (2,1,1,1,1),\qquad (1,1,1,1,1,1).\]
Indeed, use the first three parts if $a\ge4$, four if $a=3$, five if $a=2$, and six for an elementary group. Each of these types is absent from Sand's list \eqref{eq:list}, while every smaller remaining type occurs there. Consequently $G$ is one of these four groups. The two exceptional partitions in \cite[Theorem~16]{HOS} are $(2,2,2)$ and $(2,2,1,1)$. Each contains $(2,2,1)$ and has already been excluded. The four remaining groups all have
the \ReD\ property.

\smallskip
\textit{Case~3.} Noncyclic mixed groups. For each product $G=P\times T$ in Proposition~\ref{prop:types}, we exclude full rank by the indicated argument.

If $P=C_p^2$ with $p\ge5$, or $P=C_3^3$, or $P=C_9\times C_3$, and $T=C_q$ is cyclic of prime order, then Proposition~\ref{prop:oddprime} excludes full rank.

If $P=C_3^2$, we split according to $T$. When $T=C_{\ell m}$ with $\ell,m$ distinct primes, Proposition~\ref{prop:distinct} excludes full rank. When $T=C_{q^2}$ with $q\ge5$, Proposition~\ref{prop:repeat} excludes full rank. When $T=C_4$ or $T=C_2^2$, Proposition~\ref{prop:36} excludes full rank.

For the noncyclic $2$-components we group by the odd part $T$, which determines the cyclic coordinate used in the argument. If $T=C_q$ is cyclic of prime order and $P$ is one of $C_2^5$, $C_4^2$, $C_4\times C_2^2$, or $C_8\times C_2$, then Proposition~\ref{prop:one} excludes full rank. If $P$ is $C_4\times C_2$ or $C_2^3$ and $T=C_{qr}$ with $q,r$ distinct odd primes, then Proposition~\ref{prop:several} excludes full rank. If $P=C_2^2$ and $T=C_{qrs}$ with $q,r,s$ distinct odd primes, then Proposition~\ref{prop:several} again excludes full rank. If $P=C_2^2$ and $T=C_{q^4}$, then Proposition~\ref{prop:fourth} excludes full rank. If $P$ is $C_2^4$ or $C_4\times C_2$ and $T=C_{q^2}$, then Proposition~\ref{prop:square} excludes full rank. If $P=C_2^3$ and $T=C_{q^3}$, then Proposition~\ref{prop:cube} excludes full rank. Finally, if $P=C_2^2$ and $T=C_{q^2r}$ with $q,r$ distinct odd primes, then Proposition~\ref{prop:last} excludes full rank.

These cases cover every noncyclic mixed group in Proposition~\ref{prop:types}, and each leads to a contradiction with full rank. Together with Cases 1 and 2, this proves Theorem~\ref{thm:scope:intro}.
\end{proof}

\medskip

\noindent \textbf{Acknowledgements} The author is supported by the National Natural Science Foundation of China (12401453). 

\medskip

\noindent \textbf{Declaration on the use of AI} ChatGPT 6.3 was used for streamlining the proofs, checking calculations and arguments, and polishing the language. The author has reviewed and verified all statements and proofs and take full responsibility for the content of this paper

%


\end{document}